\documentclass[11pt]{article}
\usepackage[round]{natbib}

\usepackage{graphicx}
\usepackage{algorithm}
\usepackage[noend]{algorithmic}
\usepackage{amsthm,amsmath,amssymb,amsfonts}
\usepackage[margin=1in]{geometry}
\usepackage{enumitem}
\usepackage{multirow}
\usepackage{booktabs}
\usepackage{xcolor}
\usepackage{tikz}
\usetikzlibrary{arrows.meta,patterns,calc,positioning,decorations.pathreplacing}
\usepackage{authblk}
\usepackage{hyperref}
\hypersetup{colorlinks=true,linkcolor=blue!60!black,citecolor=blue!60!black,urlcolor=blue!60!black}

\newtheorem{definition}{Definition}
\newtheorem{theorem}{Theorem}
\newtheorem{corollary}{Corollary}
\newtheorem{proposition}{Proposition}
\newtheorem{remark}{Remark}
\newtheorem{lemma}{Lemma}

\tikzstyle{vertex}=[circle, draw, inner sep=0pt, minimum size=1.5em]
\tikzstyle{hvertex}=[circle, draw, fill=blue!30, inner sep=0pt, minimum size=1.5em]
\tikzstyle{pvertex}=[circle, draw, fill=red!30, inner sep=0pt, minimum size=1.5em]
\tikzstyle{gvertex}=[circle, draw, fill=green!30, inner sep=0pt, minimum size=1.5em]

\newcommand{\dist}{\operatorname{dist}}
\newcommand{\ecc}{\operatorname{ecc}}
\newcommand{\LIP}{\textsc{LIP}}

\title{The Longest Induced Path Problem: Approximation Hardness, Primal Heuristics, and MIP Formulations}
\author[1]{Samuel Kroger}
\author[2]{Hamidreza Validi}
\affil[1]{Data Science Program, Austin College\\ \texttt{skroger@austincollege.edu}}
\affil[2]{Department of Industrial, Manufacturing \& Systems Engineering, Texas Tech University\\ \texttt{hvalidi@ttu.edu}}
\date{\today}

\begin{document}
\maketitle

\begin{abstract}
The longest induced path problem (LIP) seeks a maximum-cardinality vertex subset that induces a simple path in a graph. We first establish an exact identity linking the longest induced path in the 1-subdivision of a graph to the longest path in the original graph, and show that this transformation preserves approximation ratios. Consequently, LIP admits no polynomial-time constant-factor approximation even on bipartite graphs unless P${}={}$NP, and no $2^{(\log N)^{1-\varepsilon}}$-factor approximation on $N$-vertex bipartite graphs for any $\varepsilon>0$ unless NP admits quasi-polynomial deterministic simulation. This hardness underscores the importance of strong primal methods and exact optimization. We develop a polynomial-time multi-strategy core heuristic, augmented by targeted time-limited post-processing procedures. On the 23 challenging benchmark instances of~\citet{marzo2022}, the heuristic improves the state-of-the-art G-HLIPP heuristic incumbent on 21 instances. We then use the heuristic to warm-start two complementary exact methods: a separator-based branch-and-cut formulation and a compact flow-based formulation strengthened by additional valid inequalities. Across the same benchmark set, the best gap obtained from the two MIP formulations improves the best gap reported by~\citet{marzo2022} on 21 of 23 instances and proves optimality for three open toroidal instances.
\end{abstract}


\section{Introduction}\label{sec:intro}

\begin{figure}[ht!]
\centering
\begin{tikzpicture}[scale=1.1]
  \begin{scope}[shift={(-4.5,0)}]
    \node[font=\bfseries] at (1.5,2.5) {(a) A graph $G$};
    \node[vertex] (a) at (0,1.5) {$1$};
    \node[vertex] (b) at (1.5,1.5) {$2$};
    \node[vertex] (c) at (3,1.5) {$3$};
    \node[vertex] (d) at (0,0) {$4$};
    \node[vertex] (e) at (1.5,0) {$5$};
    \node[vertex] (f) at (3,0) {$6$};
    \node[vertex] (g) at (1.5,-1.5) {$7$};

    \draw (a)--(b); \draw (b)--(c);
    \draw (a)--(d); \draw (b)--(e);
    \draw (c)--(f); \draw (d)--(e);
    \draw (e)--(f); \draw (e)--(g);
    \draw (d)--(g); \draw (a)--(e);
  \end{scope}

  \begin{scope}[shift={(0.8,0)}]
    \node[font=\bfseries] at (1.5,2.5) {(b) A path (not induced)};
    \node[pvertex] (a) at (0,1.5) {$1$};
    \node[vertex] (b) at (1.5,1.5) {$2$};
    \node[vertex] (c) at (3,1.5) {$3$};
    \node[pvertex] (d) at (0,0) {$4$};
    \node[pvertex] (e) at (1.5,0) {$5$};
    \node[vertex] (f) at (3,0) {$6$};
    \node[pvertex] (g) at (1.5,-1.5) {$7$};

    \draw[gray!40] (a)--(b); \draw[gray!40] (b)--(c);
    \draw[very thick, red!60] (a)--(d); \draw[gray!40] (b)--(e);
    \draw[gray!40] (c)--(f); \draw[very thick, red!60] (d)--(e);
    \draw[gray!40] (e)--(f); \draw[very thick, red!60] (e)--(g);
    \draw[very thick, dashed, red!60] (d)--(g);
    \draw[very thick, dashed, red!60] (a)--(e);  
  \end{scope}

  \begin{scope}[shift={(6.2,0)}]
    \node[font=\bfseries] at (1.5,2.5) {(c) Longest induced path};
    \node[hvertex] (a) at (0,1.5) {$1$};
    \node[hvertex] (b) at (1.5,1.5) {$2$};
    \node[hvertex] (c) at (3,1.5) {$3$};
    \node[hvertex] (d) at (0,0) {$4$};
    \node[vertex] (e) at (1.5,0) {$5$};
    \node[hvertex] (f) at (3,0) {$6$};
    \node[hvertex] (g) at (1.5,-1.5) {$7$};

    \draw[very thick, blue!60] (a)--(b); \draw[very thick, blue!60] (b)--(c);
    \draw[very thick, blue!60] (a)--(d); \draw[gray!40] (b)--(e);
    \draw[very thick, blue!60] (c)--(f); \draw[gray!40] (d)--(e);
    \draw[gray!40] (e)--(f); \draw[gray!40] (e)--(g);
    \draw[very thick, blue!60] (d)--(g);
    \draw[gray!40] (a)--(e);
  \end{scope}
\end{tikzpicture}
\caption{Example of the longest induced path problem. (a) A graph $G$ on 7 vertices. (b) The path $1\!-\!4\!-\!5\!-\!7$ is not induced because of edges $\{1,5\}$ and $\{4,7\}$. (c) The path $7\!-\!4\!-\!1\!-\!2\!-\!3\!-\!6$ is a longest induced path.}
\label{fig:lip_example}
\end{figure}
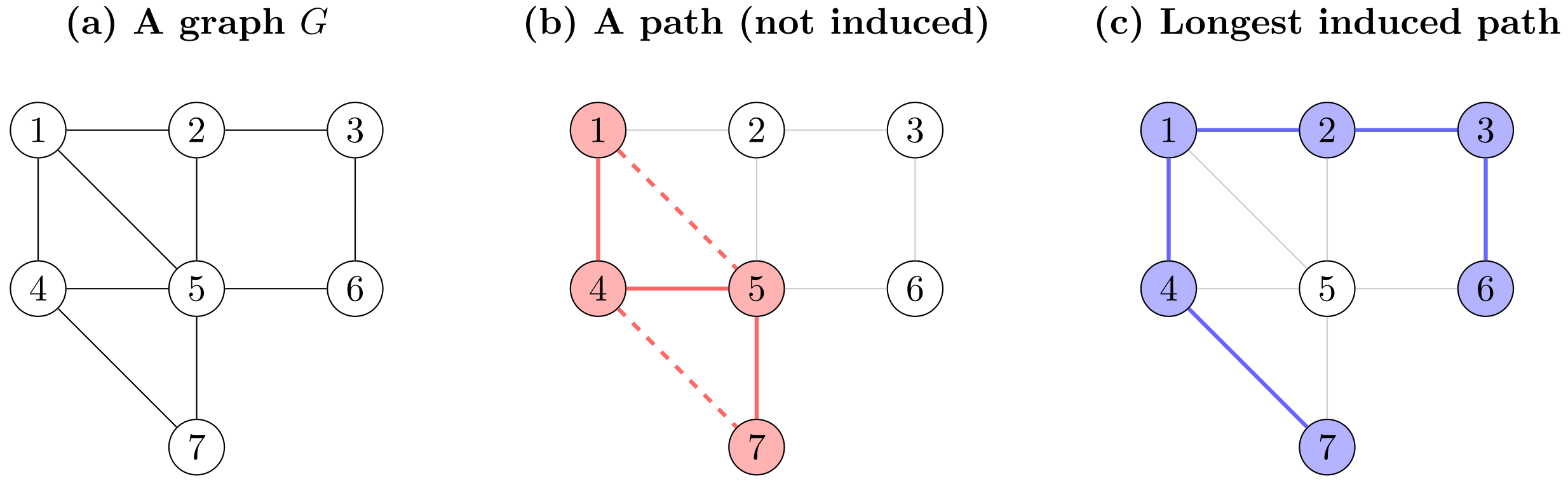

Given a simple undirected graph $G=(V,E)$ with $n:=|V|$ and $m:=|E|$, the \emph{longest induced path problem} (\LIP) seeks a maximum-cardinality vertex subset $W \subseteq V$ such that the induced subgraph $G[W]$ is a simple path.  The requirement that the path be \emph{induced} (no two non-consecutive vertices are adjacent) distinguishes \LIP{} from the classical longest path problem and makes it fundamentally harder in several respects.  Figure~\ref{fig:lip_example} illustrates the distinction: a path through four vertices may fail to be induced because of a shortcut edge between non-consecutive vertices 1 and 5, whereas the longest induced path avoids all such shortcuts by excluding problematic vertices.

The problem is NP-hard, and its decision version is NP-complete~\citep{garey1979}.  Two applications show why the \emph{induced} requirement, rather than mere connectivity along a path, is the operative modeling primitive.  On the hypercube $Q_n$, whose edges join binary words at Hamming distance~1, a path lists codewords in which consecutive words differ in one bit; if the path is induced, non-consecutive codewords differ in at least two, so no single bit flip carries one codeword onto another and every single-bit error is detectable.  A longest induced path in $Q_n$ is therefore exactly a longest single-error-detecting Gray code, the classical \emph{snake-in-the-box} problem of~\citet{kautz1958}, whose optimal lengths are known only for $n\le 8$~\citep{ostergard2015}: the chordless condition is the error-detection guarantee itself.  In a network, an induced $s$--$t$ route admits no shortcut, so every interior node is essential; the length of a longest such route is the \emph{monophonic distance}~\citep{santhakumaran2011}, and its maximum over all pairs, the \emph{induced detour number} of~\citet{buckley1988}, is one less than the optimal value of \LIP{}.  Whereas the diameter records best-case reachability, this records the worst case, and is used to assess networks whose interior vertices may fail~\citep{matsypura2019,albert2000}; its non-induced analogue is the detour distance of~\citet{chartrand1993}.

Despite these applications, exact and approximate solution methods for \LIP{} have appeared only recently.
\citet{matsypura2019} proposed three compact integer programming formulations and an iterative MIP-based algorithm.
\citet{bokler2020} introduced branch-and-cut methods based on cutset constraints and clique inequalities, providing stronger LP relaxations than those of~\citet{matsypura2019}.
\citet{marzo2021} developed exact backtracking and greedy heuristics, and~\citet{marzo2022} proposed two new exponential-size formulations (one based on explicit cycle elimination and one based on cutset constraints), together with a branch-and-cut procedure.
We refer the reader to the tutorial of \citet{melo2023tutorial} for a broad overview of MIP formulations for induced subgraph problems.

Our work relates to a broader computational optimization line on hard graph and network problems, where connectivity-enforcing formulations and dynamically separated valid inequalities have played a central role~\citep{lee1996,rehfeldt2022,salemi2020,validi2020,lu2022,zhang2026}.  The same perspective is relevant for \LIP{}, where capturing global structural requirements tractably is a main modeling challenge.  On the primal side, prior work suggests that no single heuristic dominates across heterogeneous instances~\citep{dunning2018,sugishita2024}, motivating our multi-strategy framework and testing across distinct instance classes.

Despite this recent progress, three gaps remain. First, while approximation hardness for \LIP{} on general graphs is classical~\citep{berman1992,bokler2020}, the approximability of \LIP{} on restricted graph classes is not understood; in particular, the known hardness constructions are far from bipartite, and it is on highly structured classes, such as hypercubes (which are bipartite) and toroidal grids, that some of the hardest benchmark instances live. Second, because the approximability picture has been unclear, theoretical guidance on the role of strong primal methods has been limited. Third, connectivity in \LIP{} has been modeled mainly through cycle-elimination and cutset ideas; separator-based node-connectivity models have not been exploited here, and flow-based formulations have received little attention. These issues are connected: establishing that \LIP{} is intrinsically hard to approximate helps justify the emphasis on strong primal heuristics and exact optimization, even though it does not by itself prescribe algorithmic design choices.

\noindent A list of our contributions is provided below:
\begin{enumerate}[label=(\roman*)]
    \item \textbf{A new hardness-of-approximation result for \LIP{}.}
    We prove an exact identity linking \LIP{} on 1-subdivisions to the classical longest path problem (Proposition~\ref{prop:subdivision}) and show that this transformation is approximation preserving (Theorem~\ref{thm:inapprox}).  This yields, to the best of our knowledge, the first inapproximability results for \LIP{} on \emph{bipartite} graphs: no constant-factor approximation unless $\mathrm{P}=\mathrm{NP}$, and no $2^{(\log N)^{1-\varepsilon}}$-factor approximation unless NP admits quasi-polynomial deterministic simulation (Corollaries \ref{cor:const} and~\ref{cor:subpoly}).

    \item \textbf{A multi-strategy primal heuristic.}
    We design a polynomial-time core heuristic that combines eccentricity-guided extension, three scoring functions, limited backtracking, and deep restarts, augmented by bipartite-aware DFS trials with anti-future scoring and time-limited CP-SAT post-processing. The heuristic consistently improves upon the best published incumbents reported by~\citet{marzo2022} on their hard-to-solve extended benchmark.

    \item \textbf{Two complementary exact formulations with new valid inequalities.}
    We formulate \LIP{} using $a,b$-separator inequalities separated lazily at integer incumbents via an $O(n+m)$ restricted-BFS routine adapted from~\citet{fischetti2017}, and we develop a compact flow-based formulation (Section~\ref{sec:formulation}).  Both formulations are strengthened by the induced 4-cycle constraints of~\citet{marzo2022} together with two new families introduced here: common-neighbor cuts (Proposition~\ref{prop:cn}) and a bipartite balance equality (Proposition~\ref{prop:bip}).

    \item \textbf{A validated, openly available code base for \LIP{}.}
    No implementation of the previously published \LIP{} formulations is publicly available.  We therefore release, together with our own models, re-implementations of the position-indexed model of~\citet{matsypura2019}, the cut model of~\citet{bokler2020}, and the cycle-elimination and cutset models of~\citet{marzo2022}, all on a common code base with a common objective convention.  Every model is checked against exhaustive enumeration on small graphs and cross-validated for mutual consistency at instance scale, and the reproducible instance generator, results and solver logs are included, so that future work can compare against these formulations without re-deriving them.

    \item \textbf{Improved computational results on challenging benchmark instances.}
    On the 23 challenging benchmark instances of~\citet{marzo2022}, our heuristic improves the G-HLIPP incumbent on 21 instances, while the best gap obtained across both MIP formulations improves the best combined gap of~\citet{marzo2022} on 21 of 23 instances, with an average improvement of 6.7 percentage points. Furthermore, three toroidal instances are solved to optimality.
\end{enumerate}

\noindent The remainder of the paper is organized as follows. Section~\ref{sec:background} introduces notation, preliminaries, and the computational setup. Section~\ref{sec:approx} establishes the approximation-hardness result. Section~\ref{sec:heuristic} develops the multi-strategy heuristic and its analysis. Section~\ref{sec:formulation} presents the two MIP formulations and the corresponding computational study. Section~\ref{sec:conclusion} concludes the paper.
\section{Notation, Preliminaries, and Computational Setup}\label{sec:background}

We consider a simple, undirected graph $G = (V, E)$ with vertex set $V = \{0, 1, \ldots, n-1\}$, edge set~$E$, $n:=|V|$, and $m :=|E|$.  For $v \in V$, let $N(v) = \{u \in V : \{u,v\} \in E\}$ denote the open neighborhood and $\deg(v) = |N(v)|$ the degree.  We write $\Delta = \max_{v \in V} \deg(v)$ for the maximum degree of~$G$.  For $S \subseteq V$, let $G[S] = (S, E(S))$ be the subgraph induced by~$S$, where $E(S) = \{\{u,v\} \in E : u,v \in S\}$.  For a vertex set~$U$, we define $\delta(U) = \{\{u,w\} \in E : u \in U,\, w \notin U\}$.  For disjoint $U, W \subseteq V$, let $E(U,W) = \{\{u,w\} \in E : u \in U,\, w \in W\}$.
A \emph{path} in~$G$ is a sequence of distinct vertices $v_1, v_2, \ldots, v_k$ with $\{v_i, v_{i+1}\} \in E$ for $i = 1, \ldots, k-1$.  The path is \emph{induced} if $G[\{v_1, \ldots, v_k\}]$ contains no edges other than $\{v_i, v_{i+1}\}$.  The \emph{order} of the path is~$k$ (the number of vertices).  We write $V(P) = \{v_1,\dots,v_k\}$ for the vertex set of a path $P=(v_1,\dots,v_k)$, and, for a vertex $w \notin V(P)$, we let $P \circ w := (v_1, \ldots, v_k, w)$ denote the sequence obtained by appending~$w$ to the end of~$P$.
For a vertex \(v\in V\), let \(\mathcal C(v)\) denote the connected component containing \(v\).  
The eccentricity of \(v\) is defined by
\[
\ecc(v)=\max_{u\in \mathcal C(v)} \dist(v,u).
\]
Hence, if \(G\) is connected, this is the usual graph-theoretic eccentricity; if \(G\) is disconnected, distances are taken only within the component of \(v\).

All experiments were conducted on a 64-bit, x64-based machine equipped with an Intel(R)
Core(TM) Ultra~9~285 processor (2.50~GHz) and 64.0~GB of RAM.
We implemented our algorithms in \texttt{Python} and solved the proposed MIP formulations using
\texttt{Gurobi}~13.0.0 \citep{gurobi2024}.
Our implementation, the benchmark instances, and the complete result and log files are publicly
available at
\url{https://github.com/hamidrezavalidi/Longest_Induced_Path_Problem/tree/main}.
We requested the source code for the formulations and heuristics of~\citet{marzo2022} from the authors; however, they declined to share it. Consequently, all comparisons with their results throughout this paper are based on the numerical values reported in their published tables rather than on reruns of their implementation on our hardware.

We evaluate our approach on the 23 hard-to-solve larger instances introduced by~\citet{marzo2022} as a separate extended benchmark.  Their cycle-elimination model solves all but one of the 1{,}065 pre-existing benchmark instances, so they designed this new test set specifically to stress exact approaches beyond that benchmark, allowing one hour per run; it therefore serves as a stress test that concentrates computational effort where current approaches are weakest.
They comprise:
\begin{itemize}
\item three \emph{hypercube graphs} ($k$-cube, $k\in\{7,8,9\}$, with $2^k$ vertices), for
  which \LIP{} is equivalent to the snake-in-the-box problem~\citep{kautz1958,ostergard2015};
\item six \emph{2-connected random graphs} (``Rand'') on 200 and 300 vertices with three
  density levels each, originally from~\citet{carrabs2011};
\item three \emph{toroidal grid graphs} (``Toro'') on $10\!\times\!10$, $20\!\times\!20$,
  and $23\!\times\!23$ grids;
\item ten large \emph{Barab\'{a}si--Albert scale-free networks} on 1{,}000 vertices
  ($d=10$; ``ba.1000.10'') and 1{,}485 vertices ($d=3$; ``ba.1000.3''); and
\item the \texttt{yeast} protein-interaction network ($n=2{,}361$, $m=6{,}646$).
\end{itemize}

Table~\ref{tab:instance_summary} summarizes the 23 benchmark instances by graph class, reporting their sizes, densities, and maximum eccentricities.
The last column reports $\max_{v\in V}\ecc(v)$; for the disconnected \texttt{yeast} graph, we report the maximum \emph{finite} eccentricity over its connected components.

\begin{table}[ht!]
\centering
\small
\caption{Benchmark instances used in the computational study.
}
\label{tab:instance_summary}
\setlength{\tabcolsep}{6pt}
\renewcommand{\arraystretch}{1.05}
\begin{tabular}{llrrrr}
\toprule
Class & Instance & $n$ & $m$ & Density & $\max_{v\in V}\ecc(v)$ \\
\midrule

\multirow{3}{*}{Hypercube}
& \texttt{7-cube} & 128 & 448 & 0.0551 & 7 \\
& \texttt{8-cube} & 256 & 1,024 & 0.0314 & 8 \\
& \texttt{9-cube} & 512 & 2,304 & 0.0176 & 9 \\
\midrule

\multirow{6}{*}{Random}
& \texttt{Rand\_200\_796\_10203} & 200 & 796 & 0.0400 & 5 \\
& \texttt{Rand\_200\_3184\_11203} & 200 & 3,184 & 0.1600 & 3 \\
& \texttt{Rand\_200\_12139\_12283} & 200 & 12,139 & 0.6100 & 2 \\
& \texttt{Rand\_300\_1644\_12739} & 300 & 1,644 & 0.0367 & 4 \\
& \texttt{Rand\_300\_7026\_13787} & 300 & 7,026 & 0.1567 & 3 \\
& \texttt{Rand\_300\_27209\_14811} & 300 & 27,209 & 0.6067 & 2 \\
\midrule

\multirow{3}{*}{Toroidal}
& \texttt{Toro\_10\_10\_1187} & 100 & 200 & 0.0404 & 10 \\
& \texttt{Toro\_20\_20\_2283} & 400 & 800 & 0.0100 & 20 \\
& \texttt{Toro\_23\_23\_2595} & 529 & 1,058 & 0.0076 & 22 \\
\midrule

\multirow{5}{*}{BA ($d=10$)}
& \texttt{ba.1000.10.0} & 1,000 & 9,900 & 0.0198 & 4 \\
& \texttt{ba.1000.10.1} & 1,000 & 9,900 & 0.0198 & 4 \\
& \texttt{ba.1000.10.2} & 1,000 & 9,900 & 0.0198 & 4 \\
& \texttt{ba.1000.10.3} & 1,000 & 9,900 & 0.0198 & 4 \\
& \texttt{ba.1000.10.4} & 1,000 & 9,900 & 0.0198 & 4 \\
\midrule

\multirow{5}{*}{BA ($d=3$)}
& \texttt{ba.1000.3.0} & 1,485 & 13,860 & 0.0126 & 6 \\
& \texttt{ba.1000.3.1} & 1,485 & 13,860 & 0.0126 & 6 \\
& \texttt{ba.1000.3.2} & 1,485 & 13,860 & 0.0126 & 6 \\
& \texttt{ba.1000.3.3} & 1,485 & 13,860 & 0.0126 & 6 \\
& \texttt{ba.1000.3.4} & 1,485 & 13,860 & 0.0126 & 6 \\
\midrule

\multirow{1}{*}{Yeast}
& \texttt{yeast} & 2,361 & 6,646 & 0.0024 & 11 \\
\bottomrule
\end{tabular}
\end{table}

\section{Approximation Hardness}\label{sec:approx}

Approximation hardness and heuristic design are often discussed separately, but for \LIP{} they are closely linked.
If the problem is already hard to approximate on structurally benign graphs, then practical progress is more likely to come from exact methods and strong primal heuristics than from polynomial-time approximation guarantees.
\citet{karger1997} prove that the \emph{longest path} problem admits no polynomial-time constant-factor approximation unless P${}\!=\!{}$NP, and establish a stronger subpolynomial inapproximability barrier under a quasi-polynomial-time complexity assumption; these results do not directly transfer to \LIP{} because the induced-path restriction changes the feasible set.
In this section, we establish approximation-hardness results for \LIP{} restricted to bipartite graphs via an approximation-preserving reduction through $1$-subdivisions.

\subsection{Structural relationship via 1-subdivision}

Given a graph $G = (V,E)$, the \emph{1-subdivision} $\operatorname{sub}(G)$ is obtained by replacing each edge $\{u,v\} \in E$ with a 2-path $u$--$w_{uv}$--$v$, where $w_{uv}$ is a new \emph{subdivision vertex}.  The resulting graph $H = \operatorname{sub}(G)$ has $n + m$ vertices and $2m$ edges, and is bipartite: original vertices on one side and subdivision vertices on the other.

Let $\mathrm{LP}(G)$ denote the order (number of vertices) of a longest simple path in~$G$, and $\LIP(H)$ the order of a longest induced path in~$H$.

\begin{proposition}[Subdivision identity]\label{prop:subdivision}
For any graph $G = (V,E)$ with at least one edge,
\[
\operatorname{LIP} (\operatorname{sub}(G)) \;=\; 2\,\mathrm{LP}(G) - 1.
\]
\end{proposition}

\begin{proof}
Let $H = \operatorname{sub}(G)$.  The graph~$H$ is bipartite with parts $V$ (original) and $W = \{w_e : e \in E\}$ (subdivision).  Two original vertices are never adjacent in~$H$, two subdivision vertices are never adjacent, and each $w_{uv}$ has exactly two neighbors: $u$ and $v$.

\medskip
\noindent\emph{(Lower bound: $\operatorname{LIP}(H) \ge 2\,\mathrm{LP}(G) - 1$.)}
Let $P_G = (v_0, v_1, \ldots, v_k)$ be a longest path in~$G$, so $\mathrm{LP}(G) = k+1$.  Define
\[
P_H = (v_0,\; w_{v_0 v_1},\; v_1,\; w_{v_1 v_2},\; \ldots,\; w_{v_{k-1} v_k},\; v_k),
\]
a path of $2k+1$ vertices in~$H$.  We claim $P_H$ is induced.  Consider any two non-consecutive vertices on~$P_H$:
\begin{itemize}[leftmargin=*]
\item Two original vertices $v_i, v_j$ ($|i-j| \ge 2$): not adjacent in~$H$ because originals form an independent set in the bipartite graph~$H$.
\item Two subdivision vertices $w_{e_i}, w_{e_j}$: not adjacent because subdivisions form an independent set.
\item Original $v_i$ and subdivision $w_{e_j}$ (non-consecutive on $P_H$): $w_{e_j}$ is adjacent only to $v_j$ and~$v_{j+1}$.  Their positions on $P_H$ are $2i$ and $2j+1$; they are consecutive on~$P_H$ iff $i = j$ or $i = j+1$.  For a non-consecutive pair, $i \ne j$ and $i \ne j+1$, so $v_i \notin \{v_j, v_{j+1}\}$ (all $v_i$ are distinct), hence no edge.
\end{itemize}
Thus $\LIP(H) \ge 2k + 1 = 2\,\mathrm{LP}(G) - 1$.

\medskip
\noindent\emph{(Upper bound: $\operatorname{LIP}(H) \le 2\,\mathrm{LP}(G) - 1$.)}
Let~$Q$ be any induced path in~$H$.  If $|Q| = 1$, then $|Q| \le 2\,\mathrm{LP}(G) - 1$ since $G$ has an edge and hence $\mathrm{LP}(G) \ge 2$; assume $|Q| \ge 2$.  Since~$H$ is bipartite, $Q$ alternates between original and subdivision vertices.  Let $p$ denote the number of original vertices and $q$ the number of subdivision vertices on~$Q$.  The original vertices, read in path order, form a simple path $R = (u_0, u_1, \ldots, u_{p-1})$ in~$G$: each consecutive pair $u_i, u_{i+1}$ is connected through the intermediate subdivision vertex $w_{\{u_i,u_{i+1}\}}$, certifying $\{u_i, u_{i+1}\} \in E$.  We consider three cases based on the endpoint types.

\smallskip
\noindent\emph{Case~1: Both endpoints of~$Q$ are original vertices.}
Then $Q$ has the form $(u_0, w_{e_0}, u_1, \ldots, w_{e_{p-2}}, u_{p-1})$, so $q = p - 1$ and $|Q| = 2p - 1$.  Since $R$ is a path of~$p$ vertices in~$G$, we have $\mathrm{LP}(G) \ge p$, giving $|Q| = 2p - 1 \le 2\,\mathrm{LP}(G) - 1$.

\smallskip
\noindent\emph{Case~2: Exactly one endpoint of~$Q$ is a subdivision vertex.}
Suppose $Q$ begins with $w_{e_{-1}}$ and ends with $u_{p-1}$ (the other case is symmetric).  Then $q = p$ and $|Q| = 2p$.  The subdivision vertex $w_{e_{-1}}$ has exactly two neighbors in~$H$: $u_0$ (its successor on~$Q$) and some other original vertex~$u'$, where $e_{-1} = \{u', u_0\}$.  Since $Q$ is induced, $u'$ cannot appear among $u_1, \ldots, u_{p-1}$ (otherwise the edge $\{w_{e_{-1}}, u'\}$ would be a shortcut), and $u' \ne u_0$ because $e_{-1}$ is an edge.  Therefore $u' \notin V(R)$, and the extended sequence $(u', u_0, u_1, \ldots, u_{p-1})$ is a simple path in~$G$ of $p+1$ vertices.  Hence $\mathrm{LP}(G) \ge p + 1$, giving $|Q| = 2p \le 2(p+1) - 2 = 2\,\mathrm{LP}(G) - 2 < 2\,\mathrm{LP}(G) - 1$.

\smallskip
\noindent\emph{Case~3: Both endpoints of~$Q$ are subdivision vertices.}
Then $Q$ begins with $w_{e_{-1}}$ and ends with $w_{e_{p-1}}$, so $q = p + 1$ and $|Q| = 2p + 1$.  As in Case~2, $w_{e_{-1}}$ has a neighbor $u' \notin V(R)$ with $e_{-1} = \{u', u_0\}$, and $w_{e_{p-1}}$ has a neighbor $u'' \notin \{u_0, \ldots, u_{p-2}\}$ with $e_{p-1} = \{u_{p-1}, u''\}$ and $u'' \ne u_{p-1}$.

If $u' \ne u''$, then $(u', u_0, u_1, \ldots, u_{p-1}, u'')$ is a simple path in~$G$ of $p + 2$ vertices, so $\mathrm{LP}(G) \ge p + 2$ and $|Q| = 2p + 1 \le 2(p+2) - 3 < 2\,\mathrm{LP}(G) - 1$.

If $u' = u''$, then $(u', u_0, u_1, \ldots, u_{p-1})$ is a simple path of $p + 1$ vertices, so $\mathrm{LP}(G) \ge p + 1$ and $|Q| = 2p + 1 = 2(p+1) - 1 = 2\,\mathrm{LP}(G) - 1$.

\smallskip
In all cases, $|Q| \le 2\,\mathrm{LP}(G) - 1$.

\end{proof}

\subsection{Inapproximability on bipartite graphs}

We now show that the subdivision transformation of Proposition~\ref{prop:subdivision} is approximation preserving: any approximation guarantee for \LIP{} on bipartite graphs transfers to the classical longest path problem.  The key step is that a long induced path in $\operatorname{sub}(G)$ can be converted back into a long simple path in~$G$ without losing more than half of its vertices.

\begin{lemma}[Solution recovery]\label{lem:recovery}
Let $Q$ be an induced path in $H = \operatorname{sub}(G)$.  A simple path $R'$ in~$G$ with $|R'| \ge (|Q|+1)/2$ vertices can be constructed from~$Q$ in polynomial time.
\end{lemma}

\begin{proof}
If $|Q| = 1$, return its vertex if original, and either neighbor of the subdivision vertex otherwise; then $|R'| = 1 = (|Q|+1)/2$.  Assume $|Q| \ge 2$, so $Q$ contains an original vertex.  Let $p \ge 1$ be the number of original vertices on~$Q$; as shown in the proof of Proposition~\ref{prop:subdivision}, these vertices, read in path order, form a simple path $R=(u_0,\dots,u_{p-1})$ in~$G$, and each endpoint of~$Q$ that is a subdivision vertex $w_{\{u',u\}}$ contributes an original vertex $u' \notin V(R)$ adjacent to the corresponding end of~$R$.  If both endpoints of~$Q$ are original vertices, then $|Q| = 2p-1$ and $R' := R$ has $p = (|Q|+1)/2$ vertices.  If exactly one endpoint is a subdivision vertex, then $|Q| = 2p$ and appending its unused neighbor~$u'$ yields $R'$ with $p+1 > (|Q|+1)/2$ vertices.  If both endpoints are subdivision vertices, then $|Q| = 2p+1$ and augmenting at one endpoint yields $R'$ with $p+1 = (|Q|+1)/2$ vertices.  Each construction reads $Q$ once and performs adjacency checks, so it runs in polynomial time.

\end{proof}

\begin{theorem}[Approximation transfer]\label{thm:inapprox}
Let $\rho(N)\ge 1$ be nondecreasing.  If a polynomial-time algorithm approximates \LIP{} within a factor of $\rho(N)$ on $N$-vertex bipartite graphs, then there is a polynomial-time algorithm that, for every graph~$G$ with $n$ vertices and $m$ edges, finds a simple path with at least $\mathrm{LP}(G)/\rho(n+m)$ vertices.
\end{theorem}

\begin{proof}
Given~$G$, construct $H = \operatorname{sub}(G)$, which is bipartite with $N = n+m$ vertices, and let~$Q$ be the induced path returned by the assumed algorithm on~$H$.  By Proposition~\ref{prop:subdivision}, $|Q| \ge \operatorname{LIP}(H)/\rho(N) = (2\,\mathrm{LP}(G)-1)/\rho(N)$.  Lemma~\ref{lem:recovery} then yields a simple path $R'$ in~$G$ with
\[
|R'| \;\ge\; \frac{|Q|+1}{2} \;\ge\; \frac{(2\,\mathrm{LP}(G)-1)/\rho(N)+1}{2}
\;=\; \frac{\mathrm{LP}(G)}{\rho(N)} + \frac{\rho(N)-1}{2\,\rho(N)}
\;\ge\; \frac{\mathrm{LP}(G)}{\rho(N)},
\]
where the final inequality uses $\rho(N)\ge 1$.

\end{proof}

Combining Theorem~\ref{thm:inapprox} with the hardness results of \citet{karger1997} for the (undirected) longest path problem yields two consequences for bipartite \LIP{}.

\begin{corollary}\label{cor:const}
Unless $\mathrm{P}=\mathrm{NP}$, no polynomial-time constant-factor approximation algorithm exists for \LIP{}, even when the input graph is bipartite.
\end{corollary}

\begin{proof}
A constant-factor approximation for bipartite \LIP{} would, by Theorem~\ref{thm:inapprox}, give a constant-factor approximation for the longest path problem, which is impossible unless $\mathrm{P}=\mathrm{NP}$ \citep[Corollary~2]{karger1997}.

\end{proof}

\begin{corollary}\label{cor:subpoly}
For every $\varepsilon>0$, no polynomial-time algorithm approximates \LIP{} on $N$-vertex bipartite graphs within a factor of $2^{(\log N)^{1-\varepsilon}}$, unless $\mathrm{NP} \subseteq \mathrm{DTIME}\bigl(2^{O(\log^{1/\varepsilon} n)}\bigr)$.
\end{corollary}

\begin{proof}
\citet{karger1997} show that, unless $\mathrm{NP} \subseteq \mathrm{DTIME}(2^{O(\log^{1/\varepsilon} n)})$, the longest path problem cannot be approximated within $2^{O(\log^{1-\varepsilon} n)}$, and that this holds even on bounded-degree graphs.  For a bounded-degree graph, $m = O(n)$, so $N = n + m = \Theta(n)$ and $(\log N)^{1-\varepsilon} = O(\log^{1-\varepsilon} n)$.  A $2^{(\log N)^{1-\varepsilon}}$-approximation for bipartite \LIP{} would therefore, by Theorem~\ref{thm:inapprox}, approximate the longest path on bounded-degree graphs within $2^{O(\log^{1-\varepsilon} n)}$, a contradiction.

\end{proof}

\begin{remark}
Approximation hardness for \LIP{} on general graphs is classical: \citet{berman1992} prove that \LIP{} is complete for a class of maximization problems under approximation-preserving reductions, which rules out $n^{\varepsilon}$-factor approximations for some $\varepsilon>0$ unless $\mathrm{P}=\mathrm{NP}$, and \citet{bokler2020} state an $O(|V|^{1/2-\varepsilon})$ inapproximability bound, for every $\varepsilon > 0$, obtained by combining this reduction with the clique-hardness of \citet{hastad1999}, under $\mathrm{NP}=\mathrm{ZPP}$.  Those constructions are far from bipartite, however, and many optimization problems become easier on bipartite graphs (e.g., maximum independent set and coloring are polynomial there).  Corollaries \ref{cor:const} and~\ref{cor:subpoly} show that \LIP{} enjoys no such simplification.  Whether a polynomial-factor $N^{\delta}$ hardness holds for \emph{bipartite} \LIP{} is open; by Theorem~\ref{thm:inapprox} applied to bounded-degree graphs, it would follow directly from the conjecture of \citet{karger1997} that the undirected longest path problem is NP-hard to approximate within $n^{\delta}$.
\end{remark}

\section{Multi-Strategy Heuristic}\label{sec:heuristic}

We now describe a multi-strategy heuristic that provides high-quality warm-start solutions for the MIP solver.
Since \LIP{} admits no good polynomial-time approximation guarantee (Section~\ref{sec:approx}), practical progress depends on finding strong incumbents quickly.  We adopt a multi-strategy design, consistent with the observation that heterogeneous instances often reward algorithm portfolios over any single universal rule~\citep{dunning2018,sugishita2024}.
The heuristic is run from every vertex \(v \in V\) (ordered by decreasing eccentricity) and maintains a global best path \(P^*\).
When \(G\) is disconnected, eccentricities are computed within each vertex's connected component.

\subsection{Induced-path extension}\label{subsec:extension}

The key subroutine is \emph{forward extension}: given a partial induced path $P = (v_1, \ldots, v_k)$, identify the set of \emph{eligible} vertices that can extend it.

\begin{definition}[Eligible vertex]\label{def:eligible}
Given an induced path $P = (v_1, \ldots, v_k)$ in~$G$, a vertex $w \in V \setminus V(P)$ is \emph{eligible} if:
\begin{enumerate}[leftmargin=*,label=(\roman*)]
\item $\{v_k, w\} \in E$ (adjacency to the current endpoint), and
\item $\{w, v_i\} \notin E$ for all $i = 1, \ldots, k-1$ (no shortcut to any interior vertex).
\end{enumerate}
Denote the set of eligible vertices by $\mathcal{E}(P)$.
\end{definition}

\begin{lemma}[Correctness of extension]\label{lem:extension}
If $P = (v_1, \ldots, v_k)$ is an induced path and $w \in \mathcal{E}(P)$, then $P' = (v_1, \ldots, v_k, w)$ is an induced path.
\end{lemma}

\begin{proof}
The path $P'$ uses vertices $V(P) \cup \{w\}$.  Since $w \notin V(P)$, the vertices are distinct.  The edge $\{v_k, w\} \in E$ by condition~(i).  For any non-consecutive pair $(v_i, w)$ with $i \le k-1$, condition~(ii) ensures $\{v_i, w\} \notin E$.  All non-consecutive pairs among $v_1, \ldots, v_k$ are already non-adjacent because $P$ is induced.  Hence $P'$ is an induced path.

\end{proof}

\begin{lemma}[Complexity of computing $\mathcal{E}(P)$]\label{lem:eligible_complexity}
Given precomputed adjacency sets $N(v)$ for all $v \in V$, the set $\mathcal{E}(P)$ can be computed in $O(\deg(v_k) \cdot \Delta)$ time.
\end{lemma}

\begin{proof}
Write $I := \{v_1, \ldots, v_{k-1}\}$ for the set of interior vertices of~$P$, that is, all vertices of~$P$ except the current endpoint~$v_k$.  For each $w \in N(v_k) \setminus V(P)$, condition~(ii) requires checking that $N(w) \cap I = \emptyset$.  Storing~$I$ as a hash set and the neighborhoods as sets, this test takes $O(\min(|N(w)|, |I|)) = O(\deg(w))$ time.  Summing over at most $\deg(v_k)$ candidates gives $O(\deg(v_k) \cdot \Delta)$.

\end{proof}

\subsection{Scoring functions}\label{subsec:scoring}

The heuristic selects among eligible vertices using three scoring strategies:
\begin{enumerate}[leftmargin=*]
\item \textbf{Eccentricity score:} $\sigma_{\mathrm{ecc}}(w) = \ecc(w)$.  Prefers vertices far from the graph center, favoring long paths.
\item \textbf{Look-ahead score:} $\sigma_{\mathrm{la}}(w) = |\mathcal{E}(P')|$, where $P' = P \circ w$.  Prefers vertices that keep many future options open.
\item \textbf{Min-block score:} $\sigma_{\mathrm{mb}}(w) = -|\{z \in N(w) \setminus V(P) : z \text{ is eligible before but not after adding } w\}|$.  Prefers vertices that block the fewest remaining candidates.
\end{enumerate}

\subsection{Algorithmic components}

We now describe the three building blocks of our heuristic: a greedy extension procedure, a backtracking mechanism, and a deep restart strategy.  Each component addresses a different aspect of the search space exploration, and their combination yields a robust multi-strategy approach that balances exploitation of promising directions with diversification across different regions of the solution space.

\paragraph{Greedy extension (Algorithm~\ref{alg:greedy}).}
Starting from a single vertex, the greedy extension procedure repeatedly appends the highest-scoring eligible vertex to the current partial path.  The process continues until no eligible vertex remains, at which point the constructed induced path is returned.  Although greedy extension alone cannot guarantee long paths, it provides a fast baseline solution that serves as the starting point for the more sophisticated strategies described below.

\begin{algorithm}[ht!]
\caption{Greedy Extension}
\label{alg:greedy}
\begin{algorithmic}[1]
\STATE \textbf{Input:} Graph $G$, start vertex~$v$, scoring function $\sigma$
\STATE \textbf{Output:} Induced path $P$
\STATE $P \leftarrow (v)$
\WHILE{$\mathcal{E}(P) \ne \emptyset$}
  \STATE $w^* \leftarrow \arg\max_{w \in \mathcal{E}(P)} \sigma(w)$
  \STATE $P \leftarrow P \circ w^*$
\ENDWHILE
\RETURN $P$
\end{algorithmic}
\end{algorithm}

\paragraph{Backtracking extension.}
When the greedy procedure terminates prematurely because no eligible vertex remains, backtracking offers a way to recover.  A score-guided depth-first search with a budget of~$B$ backtracks systematically explores alternative choices: when no eligible vertex exists, the algorithm pops the most recent vertex from the path and tries the next-best alternative, repeating up to $B$~times.  This limited backtracking often extends the path beyond the greedy solution without incurring the cost of an exhaustive search.

\paragraph{Deep restart.}
To escape local optima that neither greedy extension nor backtracking can overcome, we employ a deep restart strategy.  Given the current path~$P$, the procedure truncates it at a random interior position to obtain a prefix, then regrows the path using a randomized scoring function $\sigma'(w) = \sigma(w) + \eta \cdot U$, where $U \sim \mathrm{Uniform}[0,1]$ and $\eta > 0$ is a noise parameter.  The injected randomness encourages exploration of structurally different extensions.  Each restart has its own backtracking budget~$B'$, which need not equal the budget~$B$ used in \textsc{BacktrackExtend}, and the process is repeated for $R$~restarts.

\subsection{Full heuristic}
\begin{algorithm}[ht!]
\caption{Multi-Strategy Heuristic for \LIP}
\label{alg:heuristic}
\begin{algorithmic}[1]
\STATE \textbf{Input:} Graph $G = (V,E)$; backtracking budget $B$; number of deep restarts $R$; per-restart backtracking budget $B'$
\STATE \textbf{Output:} Induced path $P^*$
\STATE Compute eccentricities $\ecc(v)$ for all $v \in V$ \hfill\COMMENT{$O(n(n+m))$ via BFS}
\STATE Precompute adjacency sets $N(v)$ for all $v \in V$
\STATE Sort vertices by decreasing eccentricity
\STATE $P^* \leftarrow \emptyset$
\FOR{each vertex $v$ in sorted order}
  \FOR{each scoring function $\sigma \in \{\sigma_{\mathrm{ecc}}, \sigma_{\mathrm{la}}, \sigma_{\mathrm{mb}}\}$}
    \STATE $P \leftarrow \textsc{GreedyExtend}(G, v, \sigma)$
    \STATE \textbf{if} $|P| > |P^*|$ \textbf{then} $P^* \leftarrow P$
    \STATE $P \leftarrow \textsc{BacktrackExtend}(G, P, \sigma, B)$
    \STATE \textbf{if} $|P| > |P^*|$ \textbf{then} $P^* \leftarrow P$
    \STATE $P \leftarrow \textsc{DeepRestart}(G, P, \sigma, R, B')$
    \STATE \textbf{if} $|P| > |P^*|$ \textbf{then} $P^* \leftarrow P$
  \ENDFOR
  \IF{$|P^*| = n$}
    \STATE \textbf{break} \hfill\COMMENT{Hamiltonian induced path found}
  \ENDIF
\ENDFOR
\RETURN $P^*$
\end{algorithmic}
\end{algorithm}

The complete multi-strategy heuristic is presented in Algorithm~\ref{alg:heuristic}. It iterates over all vertices in decreasing order of eccentricity and, for each starting vertex, applies all three scoring functions. For each combination, the algorithm first runs \textsc{GreedyExtend} to obtain an initial path, then improves it via \textsc{BacktrackExtend}, and finally applies \textsc{DeepRestart} to escape local optima. The latter two subroutines operate on the incumbent path produced by the preceding stage, and therefore receive that path, rather than the start vertex, as an argument. The best path found across all starting vertices and scoring functions is returned.

\begin{theorem}[Correctness]\label{thm:heuristic_correct}
Algorithm~\ref{alg:heuristic} returns a valid induced path in~$G$.
\end{theorem}

\begin{proof}
By induction on the extension steps.  The base case $P = (v)$ is trivially an induced path of order~1.  Each extension appends an eligible vertex (Definition~\ref{def:eligible}), which by Lemma~\ref{lem:extension} preserves the induced-path property.  Backtracking removes vertices from the end of the path and re-extends, maintaining the invariant.  Deep restarts truncate to a prefix (which is still an induced path as a subpath of an induced path) and re-extend.  The global best~$P^*$ is updated only with verified induced paths.

\end{proof}

\begin{theorem}[Time complexity]\label{thm:heuristic_complexity}
Algorithm~\ref{alg:heuristic} runs in
\[
O\!\left(n(n+m) \;+\; n \cdot S \cdot \bigl(n+B+R(n+B')\bigr)\cdot \Delta^2\right)
\]
time in the worst case, where \(S=3\) is the number of scoring functions, \(B\) is the backtracking budget used in \textsc{BacktrackExtend}, \(R\) is the number of deep restarts, \(B'\) is the per-restart backtracking budget used in \textsc{DeepRestart}, and \(\Delta\) is the maximum degree.
\end{theorem}

The cost decomposes into \(O(n(n+m))\) preprocessing, one BFS from each of the $n$ vertices, a bound valid also for disconnected graphs, and the search phases.  Each extension step (computing the eligible set, updating an incremental reference-count array, evaluating a scoring function, and selecting the next vertex) costs \(O(\Delta^2)\); greedy extension performs at most \(n\) such steps, backtracking at most \(B\) more, and deep restart \(R\) rounds of at most \(n+B'\) steps.  Summing over all \(n\) start vertices and \(S=3\) scoring functions gives the bound.  The full proof appears in Appendix~\ref{app:proof_complexity}.

\begin{remark}
In practice, the heuristic terminates much faster than the worst case because: (i) the eccentricity ordering causes the optimal or near-optimal path to be found within the first few start vertices, and (ii) the Hamiltonian early-exit test $|P^*| = n$ in Algorithm~\ref{alg:heuristic} stops the search.
\end{remark}

\paragraph{Tightness of the bound.}
The principal factors in the bound are individually tight up to constants: the $O(n(n+m))$ preprocessing bound is valid for every graph and is tight, for example, on connected graphs, where every BFS scans all vertices and edges; the $\Theta(\Delta^2)$ per-step cost of Lemma~\ref{lem:eligible_complexity} is attained when the endpoint has $\Theta(\Delta)$ candidates of degree $\Theta(\Delta)$, as in hypercubes; and the $\Theta(n)$ step bound is attained when the search traverses a constant fraction of the vertices, as on toroidal grids.  It is pessimistic on dense graphs, where $\mathcal E(P)$ empties after $O(1)$ extensions.

\subsection{Performance guarantees and limitations}\label{subsec:guarantees}

We next record graph classes on which the heuristic is provably exact, identify the regime in which it is expected to struggle, and connect both observations to the design of the scoring functions.

\begin{theorem}[Exactness on structured classes]\label{thm:heur_exact}
Algorithm~\ref{alg:heuristic} returns an optimal induced path whenever $G$ is a path, a cycle, a complete graph, or a complete bipartite graph.
\end{theorem}

The proof, which analyzes \textsc{GreedyExtend} on each class, appears in Appendix~\ref{app:proof_exact}.

\paragraph{Where the heuristic struggles, and why these three scores.}
Corollary~\ref{cor:const} implies that no polynomial-time algorithm, ours included, can guarantee any constant approximation ratio unless $\mathrm{P}=\mathrm{NP}$, so poor instances necessarily exist.  In practice we observe two distinct failure regimes.  On \emph{dense} graphs, $\mathcal E(P)$ collapses quickly because each selected vertex forbids its whole neighborhood: the only two instances on which the heuristic merely ties G-HLIPP in Figure~\ref{tab:heuristic_compare} are the two densest random graphs (density $\approx0.61$), which also exhibit the largest gaps in Table~\ref{tab:mip_best}.  On sparse but highly symmetric structures such as hypercubes, the search instead stalls on long plateaus of equal-scoring candidates.  The three scores target these regimes.

Eccentricity scoring $\sigma_{\mathrm{ecc}}$ mirrors the double-BFS procedure that is exact for the longest path problem on trees (where every path is induced, so the two problems coincide) and remains effective on grid-like instances whose optimal paths join peripheral vertices.  Look-ahead scoring $\sigma_{\mathrm{la}}$ counters the collapse of $\mathcal E(P)$ by maximizing surviving candidates, the binding constraint on dense graphs.  Min-block scoring $\sigma_{\mathrm{mb}}$ penalizes vertices eliminating many candidates at once, the failure mode on scale-free graphs with hubs; consistently, the largest gains in Figure~\ref{tab:heuristic_compare} occur on the Barab\'asi--Albert families.  Since no single rule dominates, Algorithm~\ref{alg:heuristic} evaluates all three and keeps the best.

\subsection{Post-processing}\label{subsec:postprocess}

After Algorithm~\ref{alg:heuristic} completes its main loop, any remaining wall-clock budget is used for two optional post-processing phases.  First, on bipartite graphs a randomized DFS exploits color-class alternation with an \emph{anti-future} scoring function that extends the path into sparsely connected regions, breaking through plateaus look-ahead scoring cannot escape; at least half the budget is reserved for these trials.  Second, on dense graphs ($n \le 250$, density $> 0.4$), a constraint-programming (CP-SAT) step~\citep{ortools2025} iteratively extends the incumbent by one vertex using all-different, adjacency, and induced-path table constraints.  Both phases are monotone: the incumbent is replaced only when a strictly longer verified induced path is found.  Full details appear in Appendix~\ref{app:postprocess}.

\subsection{Computational experiments with the heuristic}

We next evaluate the multi-strategy heuristic against the G-HLIPP baseline of~\citet{marzo2022}.
Because the G-HLIPP code is not available (see Section~\ref{sec:background}), the comparison uses the incumbent values reported in their paper.
Each heuristic run is given a wall-clock limit of 360 seconds.
All heuristic parameter values (backtracking budgets, restart counts, noise levels, time-management thresholds, and CP-SAT activation conditions) are reported in Appendix~\ref{app:params}.  Parameter choices were determined by preliminary experiments on a small subset of instances and then fixed for all runs.  The complete implementation is available in the public repository listed in Section~\ref{sec:background}.

\begin{figure}[ht!]
\centering
\begin{tikzpicture}[x=1cm,y=1cm]
  \draw[black!12] (0.000,-0.04) -- (0.000,2.700);
  \node[below,font=\scriptsize] at (0.000,-0.04) {0};
  \draw[black!12] (1.558,-0.04) -- (1.558,2.700);
  \node[below,font=\scriptsize] at (1.558,-0.04) {50};
  \draw[black!12] (3.115,-0.04) -- (3.115,2.700);
  \node[below,font=\scriptsize] at (3.115,-0.04) {100};
  \draw[black!55] (0.000,-0.04) -- (0.000,2.700);
  \fill[black!45] (0.000,2.475) rectangle (0.065,2.625);
  \node[left,font=\tiny] at (-0.050,2.550) {\texttt{7-cube}};
  \node[right,font=\tiny,inner sep=1.4pt] at (0.065,2.550) {2.1};
  \fill[black!45] (0.000,2.250) rectangle (0.221,2.400);
  \node[left,font=\tiny] at (-0.050,2.325) {\texttt{8-cube}};
  \node[right,font=\tiny,inner sep=1.4pt] at (0.221,2.325) {7.1};
  \fill[black!45] (0.000,2.025) rectangle (0.041,2.175);
  \node[left,font=\tiny] at (-0.050,2.100) {\texttt{9-cube}};
  \node[right,font=\tiny,inner sep=1.4pt] at (0.041,2.100) {1.3};
  \fill[black!45] (0.000,1.800) rectangle (0.464,1.950);
  \node[left,font=\tiny] at (-0.050,1.875) {\texttt{R200-796}};
  \node[right,font=\tiny,inner sep=1.4pt] at (0.464,1.875) {14.9};
  \fill[black!45] (0.000,1.575) rectangle (0.623,1.725);
  \node[left,font=\tiny] at (-0.050,1.650) {\texttt{R200-3184}};
  \node[right,font=\tiny,inner sep=1.4pt] at (0.623,1.650) {20.0};
  \fill[black!15] (0.000,1.350) rectangle (0.014,1.500);
  \node[left,font=\tiny] at (-0.050,1.425) {\texttt{R200-12139}};
  \node[right,font=\tiny,inner sep=1.4pt] at (0.014,1.425) {tie};
  \fill[black!45] (0.000,1.125) rectangle (0.685,1.275);
  \node[left,font=\tiny] at (-0.050,1.200) {\texttt{R300-1644}};
  \node[right,font=\tiny,inner sep=1.4pt] at (0.685,1.200) {22.0};
  \fill[black!45] (0.000,0.900) rectangle (0.850,1.050);
  \node[left,font=\tiny] at (-0.050,0.975) {\texttt{R300-7026}};
  \node[right,font=\tiny,inner sep=1.4pt] at (0.850,0.975) {27.3};
  \fill[black!15] (0.000,0.675) rectangle (0.014,0.825);
  \node[left,font=\tiny] at (-0.050,0.750) {\texttt{R300-27209}};
  \node[right,font=\tiny,inner sep=1.4pt] at (0.014,0.750) {tie};
  \fill[black!45] (0.000,0.450) rectangle (0.290,0.600);
  \node[left,font=\tiny] at (-0.050,0.525) {\texttt{T10\_10}};
  \node[right,font=\tiny,inner sep=1.4pt] at (0.290,0.525) {9.3};
  \fill[black!45] (0.000,0.225) rectangle (0.645,0.375);
  \node[left,font=\tiny] at (-0.050,0.300) {\texttt{T20\_20}};
  \node[right,font=\tiny,inner sep=1.4pt] at (0.645,0.300) {20.7};
  \fill[black!45] (0.000,0.000) rectangle (0.421,0.150);
  \node[left,font=\tiny] at (-0.050,0.075) {\texttt{T23\_23}};
  \node[right,font=\tiny,inner sep=1.4pt] at (0.421,0.075) {13.5};
  \draw[black!12] (6.950,-0.04) -- (6.950,2.700);
  \node[below,font=\scriptsize] at (6.950,-0.04) {0};
  \draw[black!12] (8.508,-0.04) -- (8.508,2.700);
  \node[below,font=\scriptsize] at (8.508,-0.04) {50};
  \draw[black!12] (10.065,-0.04) -- (10.065,2.700);
  \node[below,font=\scriptsize] at (10.065,-0.04) {100};
  \draw[black!55] (6.950,-0.04) -- (6.950,2.700);
  \fill[black!75] (6.950,2.475) rectangle (10.545,2.625);
  \node[left,font=\tiny] at (6.900,2.550) {\texttt{ba.10.0}};
  \node[right,font=\tiny,inner sep=1.4pt] at (10.545,2.550) {115.4};
  \fill[black!75] (6.950,2.250) rectangle (10.249,2.400);
  \node[left,font=\tiny] at (6.900,2.325) {\texttt{ba.10.1}};
  \node[right,font=\tiny,inner sep=1.4pt] at (10.249,2.325) {105.9};
  \fill[black!75] (6.950,2.025) rectangle (10.801,2.175);
  \node[left,font=\tiny] at (6.900,2.100) {\texttt{ba.10.2}};
  \node[right,font=\tiny,inner sep=1.4pt] at (10.801,2.100) {123.6};
  \fill[black!75] (6.950,1.800) rectangle (10.748,1.950);
  \node[left,font=\tiny] at (6.900,1.875) {\texttt{ba.10.3}};
  \node[right,font=\tiny,inner sep=1.4pt] at (10.748,1.875) {121.9};
  \fill[black!75] (6.950,1.575) rectangle (10.209,1.725);
  \node[left,font=\tiny] at (6.900,1.650) {\texttt{ba.10.4}};
  \node[right,font=\tiny,inner sep=1.4pt] at (10.209,1.650) {104.6};
  \fill[black!45] (6.950,1.350) rectangle (7.420,1.500);
  \node[left,font=\tiny] at (6.900,1.425) {\texttt{ba.3.0}};
  \node[right,font=\tiny,inner sep=1.4pt] at (7.420,1.425) {15.1};
  \fill[black!45] (6.950,1.125) rectangle (7.517,1.275);
  \node[left,font=\tiny] at (6.900,1.200) {\texttt{ba.3.1}};
  \node[right,font=\tiny,inner sep=1.4pt] at (7.517,1.200) {18.2};
  \fill[black!45] (6.950,0.900) rectangle (7.788,1.050);
  \node[left,font=\tiny] at (6.900,0.975) {\texttt{ba.3.2}};
  \node[right,font=\tiny,inner sep=1.4pt] at (7.788,0.975) {26.9};
  \fill[black!45] (6.950,0.675) rectangle (7.660,0.825);
  \node[left,font=\tiny] at (6.900,0.750) {\texttt{ba.3.3}};
  \node[right,font=\tiny,inner sep=1.4pt] at (7.660,0.750) {22.8};
  \fill[black!45] (6.950,0.450) rectangle (7.604,0.600);
  \node[left,font=\tiny] at (6.900,0.525) {\texttt{ba.3.4}};
  \node[right,font=\tiny,inner sep=1.4pt] at (7.604,0.525) {21.0};
  \fill[black!45] (6.950,0.225) rectangle (8.508,0.375);
  \node[left,font=\tiny] at (6.900,0.300) {\texttt{yeast}};
  \node[right,font=\tiny,inner sep=1.4pt] at (8.508,0.300) {50.0};
  \node[below,font=\scriptsize] at (5.500,-0.40) {improvement of our heuristic over G-HLIPP, $\mathrm{Imp}(\%)$};
\end{tikzpicture}
\caption{Heuristic comparison under a 360-second time limit: relative improvement $\mathrm{Imp}(\%)$ of our heuristic over the G-HLIPP incumbents of~\citet{marzo2022}. Darker bars mark instances where our incumbent is more than double G-HLIPP's; ``tie'' marks equal incumbents. Per-instance incumbents and running times are available in the public repository listed in Section~\ref{sec:background}.}
\label{tab:heuristic_compare}
\end{figure}
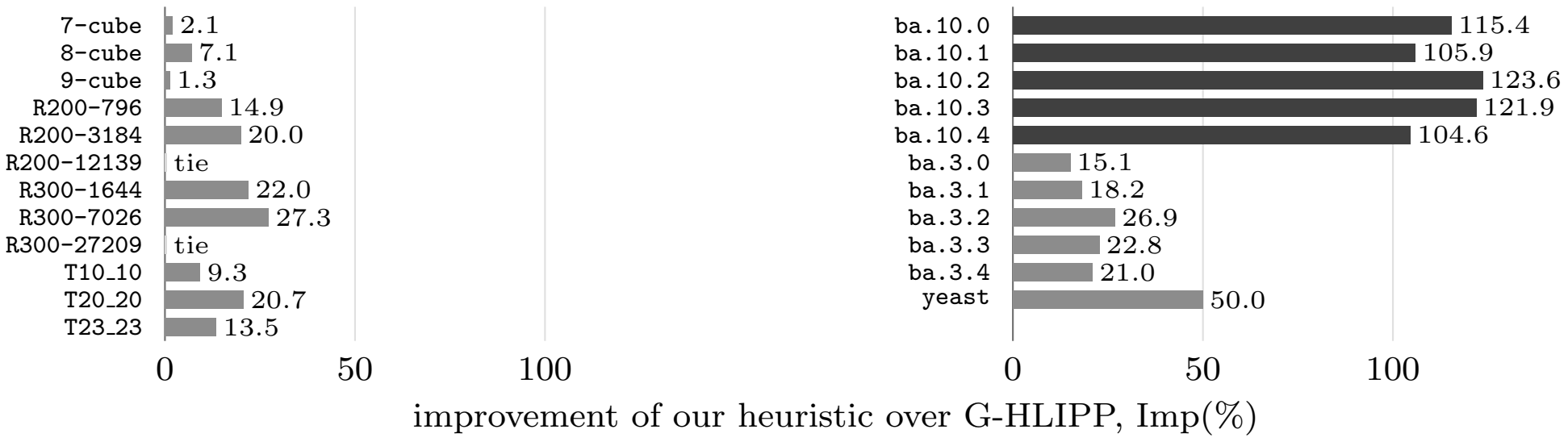

For each instance, Figure~\ref{tab:heuristic_compare} reports the relative improvement
\[
\mathrm{Imp}(\%) = \frac{\text{Ours} - \text{G-HLIPP}}{\text{G-HLIPP}} \times 100,
\]
and the observed running time in seconds.
Hence, positive values of $\mathrm{Imp}(\%)$ favor our heuristic, negative values favor G-HLIPP, and zero indicates a tie.
We use $\mathrm{Imp}$ rather than $\Delta$ here because $\Delta$ denotes the maximum degree of~$G$ throughout the paper.
All reported times are capped at $360.0$ seconds; the small overhead from termination logic is not included.

Figure~\ref{tab:heuristic_compare} shows that the proposed heuristic consistently improves upon the G-HLIPP incumbents reported by~\citet{marzo2022} across the benchmark set.
Overall, our method improves upon G-HLIPP on 21 of the 23 instances and ties on 2 instances, with no losses.
The average incumbent increases from 136.3 for G-HLIPP to 189.5 for our method, an average gain of 53.2 vertices.
The largest gains occur on the Barab\'asi--Albert families, especially for the \texttt{ba.1000.10.*} instances, where our heuristic more than doubles the G-HLIPP incumbent on every instance.
The improvements are also substantial on the toroidal family and on \texttt{yeast}, where our heuristic returns a path with 282 vertices versus 188 for G-HLIPP.
These results indicate that the multi-strategy design is robust across structurally different graph classes and provides a strong source of primal solutions for the exact method.

A set of computational experiments comparing the Base heuristic (core greedy-backtracking-restart framework only) against the Full configuration (with bipartite-aware DFS trials and CP-SAT post-processing) appears in Appendix~\ref{app:heur_sens}.  In brief, the Full heuristic improves the incumbent on 6 of the 23 instances, with the largest gains on the hypercubes and toroidal grids.  These targeted improvements eliminate the two instances where the Base configuration loses to G-HLIPP, yielding a final record of 21 wins, 2 ties, and 0 losses.

\section{MIP Formulations}\label{sec:formulation}

We now turn to the exact phase, studying two complementary formulations: a separator-based branch-and-cut model and a compact flow-based model.

We first position these models relative to existing \LIP{} formulations.  \citet{matsypura2019} propose three compact formulations, the third of which indexes vertices by their position along the path; this keeps the model polynomial in size but introduces symmetry among equivalent position assignments and yields a weak LP relaxation whose value equals the horizon regardless of the graph.  \citet{bokler2020} and~\citet{marzo2022} instead work in the vertex--edge space, enforcing connectivity through exponentially many cutset or cycle-elimination constraints separated dynamically, with~\citet{marzo2022} adding induced $4$-cycle inequalities.  Ours occupy opposite ends of this spectrum: the model of Section~\ref{subsec:sepform} retains dynamic separation but uses vertex-based $a,b$-separator inequalities, each separated exactly in $O(n+m)$ time (Section~\ref{subsec:separation}), while that of Section~\ref{subsec:flowform} is compact like~\citet{matsypura2019} but avoids position indices, and hence their symmetry, by routing a single commodity from a root.  None of these implementations is public and our request for the code of~\citet{marzo2022} was declined, so we re-implemented them ourselves and report the comparison in Section~\ref{subsec:litcomp}.

\subsection{A separator-based formulation}\label{subsec:sepform}

We formulate \LIP{} as an integer program in the space of vertex and undirected edge variables, following the broader line of connectivity-driven graph optimization~\citep{lee1996,fischetti2017,salemi2020,validi2020,rehfeldt2022,lu2022,zhang2026}.
Our key modeling choice is to enforce connectivity through $a,b$-separator inequalities rather than auxiliary flows or explicit cycle-elimination constraints, keeping the formulation close to the graph structure.

We begin by recalling the notion of a node separator.

\begin{definition}[$a,b$-separator \citep{salemi2020}]\label{def:separator}
Let $G = (V,E)$ be a graph and let $a, b \in V$ be two distinct non-adjacent vertices.  A vertex set $C \subseteq V \setminus \{a,b\}$ is an \emph{$a,b$-separator} if every path from~$a$ to~$b$ in~$G$ passes through at least one vertex of~$C$.  The separator~$C$ is \emph{minimal} if no proper subset of~$C$ is also an $a,b$-separator.  We denote by $\mathcal{N}(a,b)$ the family of all $a,b$-separators.
\end{definition}

For each vertex $v \in V$, we introduce binary variables $y_v$, $s_v$, and $t_v$ indicating, respectively, whether~$v$ is selected for the induced path, designated as its start vertex, or designated as its terminal vertex.  For each edge $\{u,v\} \in E$, a binary variable $x_{uv}$ indicates whether $\{u,v\}$ belongs to the selected path.  For a vertex~$u$, we write $x(\delta(u)) = \sum_{e \in \delta(u)} x_e$.
The formulation is provided below.
\begin{subequations}\label{eq:formulation}
\begin{align}
\max \quad & \sum_{v \in V} y_v \label{eq:obj}\\
\text{s.t.} \quad & \sum_{v \in V} s_v = 1, \label{eq:one_start}\\
& \sum_{v \in V} t_v = 1, \label{eq:one_term}\\
& s_u + t_u \le y_u, & \forall\, u \in V, \label{eq:combined}\\
& x(\delta(u)) = 2\,y_u - s_u - t_u, & \forall\, u \in V, \label{eq:degree}\\
& s_v + t_u \le 1, & \forall\, u < v,~u,v \in V, \label{eq:symbreak}\\
& y_u + y_v \le 1 + x_{uv}, & \forall\, \{u,v\} \in E, \label{eq:induced}\\
& y_a + y_b \le 1 + \sum_{c \in C} y_c, & \forall\; C \in \mathcal{N}(a,b),~\forall\, \{a,b\} \in \binom{V}{2} \notin E, \label{eq:separator}\\
& s, t, y \in \{0,1\}^{n},\quad x \in \{0,1\}^{m}. \label{eq:integrality}
\end{align}
\end{subequations}

Objective~\eqref{eq:obj} maximizes selected vertices.  Constraints \eqref{eq:one_start}--\eqref{eq:one_term} designate exactly one start and one terminal.  Constraint~\eqref{eq:combined} ensures endpoints are selected ($s_u,t_u \le y_u$) and that no vertex is both ($s_u+t_u \le 1$); it dominates the three naive constraints and reduces the size by $2n$.  Constraint~\eqref{eq:degree} is the path-degree equation: internal selected vertices have degree~2, endpoints degree~1.  Constraint~\eqref{eq:symbreak} breaks start/terminal symmetry, eliminating the reversal of each path.  Constraint~\eqref{eq:induced} enforces inducedness: if both endpoints of an edge are selected the edge must lie on the path, preventing shortcuts.

\begin{remark}\label{rem:symbreak_stronger}
Constraints~\eqref{eq:symbreak} can be replaced with the following stronger family:
\begin{equation}
s_v + \sum_{u=0}^{v-1} t_u \le 1
\qquad \forall\, v \in V,
\label{eq:symbreak_stronger}
\end{equation}
where the sum is interpreted as zero when \(v=0\).  
The family~\eqref{eq:symbreak_stronger} dominates~\eqref{eq:symbreak} in the LP relaxation, while the two families are equivalent on binary solutions.
\end{remark}

The proof appears in Appendix~\ref{app:proof_remark}.

Constraint~\eqref{eq:separator} is the $a,b$-separator inequality.  For every pair of non-adjacent vertices~$a$ and~$b$ that are both selected, every $a,b$-separator must contain at least one selected vertex; otherwise, the selected vertices could not support an $a$--$b$ path.  These inequalities enforce connectivity of the selected-vertex subgraph and eliminate incumbents consisting of a valid path together with additional detached components.  The family $\mathcal{N}(a,b)$ is exponential in general, so these constraints are separated dynamically via the lazy-constraint callback described below.

The next proposition shows that formulation~\eqref{eq:formulation} is correct.

\begin{proposition}\label{prop:formulation_correct}
Model~\eqref{eq:formulation} is correct for \LIP{} on every graph that contains at least one edge.
\end{proposition}

\emph{Proof sketch.}
The proof establishes two claims: (i)~every integer feasible solution encodes an induced path, and (ii)~every induced path can be encoded feasibly.  For~(i), the degree equations~\eqref{eq:degree} and the induced-edge constraint~\eqref{eq:induced} imply that $G[Y]$ has exactly two degree-1 vertices and all others have degree~2; connectivity then follows from the separator inequalities~\eqref{eq:separator}, since any disconnected pair would violate the corresponding constraint.  For~(ii), one sets the variables according to the path and verifies each constraint directly.  The full proof appears in Appendix~\ref{app:proof_sep}.

\subsection{Integral separation of \texorpdfstring{$a,b$}{a,b}-separator inequalities}\label{subsec:separation}

The separator inequalities~\eqref{eq:separator} are separated at integer incumbents using the algorithm of~\citet{fischetti2017}, adapted to the selected-vertex graph of the induced path model.

Let $\hat{y}$ be an integer incumbent and let $Y = \{v \in V : \hat{y}_v = 1\}$.  If $G[Y]$ is connected, no separator inequality is violated.  If $G[Y]$ is disconnected with connected components $Q_1, Q_2, \ldots, Q_p$ ($p \ge 2$), we separate one inequality for each pair of components as follows.

\begin{algorithm}[ht!]
\caption{Minimal $a,b$-Separator (adapted from \citealt{fischetti2017})}
\label{alg:separator}
\begin{algorithmic}[1]
\STATE \textbf{Input:} Graph $G$, selected vertex set $Y$, vertices $a \in Q_i$, $b \in Q_j$ ($i \ne j$)
\STATE \textbf{Output:} A minimal $a,b$-separator $N$ with $Y \cap N = \emptyset$
\STATE $C_a \leftarrow$ connected component of~$a$ in $G[Y]$
\STATE $A(C_a) \leftarrow \{v \in V \setminus C_a : \exists\, u \in C_a \text{ with } \{u,v\} \in E\}$ \hfill\COMMENT{open neighborhood of $C_a$ in $G$}
\STATE Run BFS from~$b$ in~$G$ with the rule: vertices in $A(C_a)$ may be reached but are \emph{never expanded}
\STATE $R_b \leftarrow$ set of vertices reached by this restricted BFS
\RETURN $N \leftarrow A(C_a) \cap R_b$
\end{algorithmic}
\end{algorithm}

\begin{proposition}[{\citealt{fischetti2017}}]\label{prop:separator}
Algorithm~\ref{alg:separator} returns a minimal $a,b$-separator $N$ such that $N \cap Y = \emptyset$, and the corresponding inequality $y_a + y_b \le 1 + \sum_{c \in N} y_c$ is violated at~$\hat{y}$.  The algorithm runs in $O(n + m)$ time.
\end{proposition}

\begin{remark}
For a disconnected incumbent with $p$ components, we separate $\binom{p}{2}$ inequalities (one per pair of components), each in $O(n+m)$ time.  Since $p \le |Y| \le n$, the total separation time per callback is $O(n^2(n+m))$ in the worst case, but typically $p$ is small, and the callback is very fast.
\end{remark}

\subsection{A flow-based formulation}\label{subsec:flowform}

The separator formulation is strong, but it relies on a lazy-constraint callback. As a complementary exact approach, we also consider a compact single-commodity flow formulation that enforces connectivity directly in the model.

For each vertex $v\in V$, let $y_v\in\{0,1\}$ indicate selection, let $e_v\in\{0,1\}$ indicate whether $v$ is an endpoint of the selected path, let $g_v\in\{0,1\}$ indicate a designated flow root, and let $f^r_v\ge 0$ denote flow entering $v$ from a virtual super-root. For each edge $\{u,v\}\in E$, let $x_{uv}\in\{0,1\}$ indicate whether the edge belongs to the selected induced path, and let $f_{uv},f_{vu}\ge 0$ denote the directed flows on the two arcs associated with $\{u,v\}$. The formulation is
\begin{subequations}\label{eq:flow}
\begin{align}
\max\quad & \sum_{v\in V} y_v \label{eq:flow:obj}\\[2pt]
\text{s.t.}\quad
& x_{uv} \le y_u && \forall\, \{u,v\}\in E, \label{eq:flow:xu}\\
& x_{uv} \le y_v && \forall\, \{u,v\}\in E, \label{eq:flow:xv}\\
& x_{uv} \ge y_u + y_v - 1 && \forall\, \{u,v\}\in E, \label{eq:flow:xlb}\\[2pt]
& x(\delta(v)) = 2\,y_v - e_v && \forall\, v\in V, \label{eq:flow:deg}\\
& \sum_{v\in V} e_v = 2, \label{eq:flow:twoep}\\
& e_v \le y_v && \forall\, v\in V, \label{eq:flow:epy}\\[2pt]
& \sum_{v\in V} g_v = 1, \label{eq:flow:oneroot}\\
& g_v \le y_v && \forall\, v\in V, \label{eq:flow:gy}\\[2pt]
& f_{uv} \le n\,x_{uv} && \forall\, \{u,v\}\in E, \label{eq:flow:fc1}\\
& f_{vu} \le n\,x_{uv} && \forall\, \{u,v\}\in E, \label{eq:flow:fc2}\\
& f^r_v \le n\,g_v && \forall\, v\in V, \label{eq:flow:frc}\\[2pt]
& \sum_{u\in N(v)} f_{uv} + f^r_v - \sum_{u\in N(v)} f_{vu} = y_v
&& \forall\, v\in V, \label{eq:flow:fb}\\[2pt]
& y_v,e_v,g_v \in\{0,1\} && \forall\, v\in V, \label{eq:flow:bin1}\\
& x_{uv}\in\{0,1\} && \forall\, \{u,v\}\in E, \label{eq:flow:bin2}\\
& f_{uv},f_{vu}\ge 0 && \forall\, \{u,v\}\in E, \label{eq:flow:cont1}\\
& f^r_v\ge 0 && \forall\, v\in V. \label{eq:flow:cont2}
\end{align}
\end{subequations}

Constraints~\eqref{eq:flow:xu}--\eqref{eq:flow:xlb} activate exactly the edges whose endpoints are both selected. Constraints~\eqref{eq:flow:deg}--\eqref{eq:flow:epy} impose the path degree pattern with exactly two endpoints. Constraints~\eqref{eq:flow:oneroot}--\eqref{eq:flow:fb} enforce connectivity through a single-commodity flow rooted at one selected vertex.

\begin{proposition}\label{prop:flow_correct}
Formulation~\eqref{eq:flow} is correct for \LIP{} on every graph with at least one edge.
\end{proposition}

The proof appears in Appendix~\ref{app:proof_flow}.

The flow formulation is also theoretically stronger than the separator model before separator cuts are added.

\begin{proposition}\label{prop:flow_dominates_base}
Let $P_{\textsc{Sep-Base}}^{y,x}$ denote the projection of the LP relaxation of formulation~\eqref{eq:formulation} after deleting the separator inequalities~\eqref{eq:separator}, and let $P_{\textsc{Flow}}^{y,x}$ denote the corresponding projection of the LP relaxation of~\eqref{eq:flow}. Then
\[
P_{\textsc{Flow}}^{y,x} \subseteq P_{\textsc{Sep-Base}}^{y,x}.
\]
\end{proposition}

The proof appears in Appendix~\ref{app:proof_dominance}.

\subsection{Additional valid inequalities}\label{subsec:validineq}

In the flow experiments, we strengthen formulation~\eqref{eq:flow} with three families of valid inequalities.  The first, the induced 4-cycle constraint (Proposition~\ref{prop:c4}), was introduced by~\citet{marzo2022}; we include it for completeness and adapt the proof to our variable space.  The remaining two, the common-neighbor cut (Proposition~\ref{prop:cn}) and the bipartite balance equality (Proposition~\ref{prop:bip}), are new for \LIP{} to our knowledge.

\begin{proposition}[\cite{marzo2022}]\label{prop:c4}
Let $(a,w_1,b,w_2)$ be an induced 4-cycle in~$G$. Then
\[
y_a+y_{w_1}+y_b+y_{w_2}\le 3
\]
is valid for formulation~\eqref{eq:flow}.
\end{proposition}

The proof appears in Appendix~\ref{app:proof_vi}.

\begin{proposition}\label{prop:cn}
Let $u,v\in V$ with $\{u,v\}\notin E$, and let $C=N(u)\cap N(v)$ with $|C|=k\ge 2$. Then
\[
\sum_{w\in C} y_w + (k-1)\,y_u + (k-1)\,y_v \le 2k-1
\]
is valid for formulation~\eqref{eq:flow}.
\end{proposition}

The proof appears in Appendix~\ref{app:proof_vi}.

\begin{proposition}[Bipartite balance equality]\label{prop:bip}
If $G=(L\cup R,E)$ is bipartite, every feasible solution of~\eqref{eq:flow} satisfies
\begin{equation}\label{eq:bip_balance}
2\sum_{v\in L}y_v - 2\sum_{v\in R}y_v
=
\sum_{v\in L}e_v - \sum_{v\in R}e_v.
\end{equation}
\end{proposition}

The proof appears in Appendix~\ref{app:proof_vi}.

\subsection{Computational experiments with the MIP formulations}\label{subsec:mipexp}

We evaluate both MIP formulations under a $2\times 2$ factorial design that isolates the contribution of the heuristic warm start and the valid inequalities. The four configurations are the base model, with heuristic warm start only~(+H), with valid inequalities only~(+V), and with both~(+H+V).  The budget is 3{,}600 seconds throughout: when enabled the heuristic receives up to 360~seconds and the solver the remaining $3{,}600-t_h$; otherwise the solver receives all of it.  Gurobi~13.0.0 uses \texttt{MIPFocus}${}={}$1 and \texttt{Cuts}${}={}$2 in all configurations.  The separator model uses lazy separation of $a,b$-separator inequalities; the flow model is solved directly.  When valid inequalities are enabled, the 4-cycle constraints of Proposition~\ref{prop:c4} and common-neighbor cuts of Proposition~\ref{prop:cn} are added upfront to both, together with the balance equality~\eqref{eq:bip_balance} on bipartite instances.

The optimality gap is computed as $(UB - \mathrm{Obj})/UB \times 100\%$, where Obj is the best incumbent found and UB is the final upper bound returned by Gurobi.  Because~\citet{marzo2022} use a different gap convention, we recompute their warm-start gaps from the reported Obj and UB values using the same formula.  As noted in Section~\ref{sec:background}, the code of~\citet{marzo2022} was not made available to us, so the comparison is necessarily against the results reported in their paper rather than against reruns of their implementation.

\subsubsection{Sensitivity analysis}

The full $2\times 2\times 2$ sensitivity analysis table and its detailed discussion appear in Appendix~\ref{app:mip_sens}.  Three key findings emerge: (i)~the heuristic warm start consistently improves primal performance, with the most dramatic gains on BA~($d=3$) instances; (ii)~the valid inequalities have a mixed effect: helpful on sparse instances but counterproductive on dense ones where the large cut pool overwhelms the LP solver; and (iii)~the flow-based formulation consistently produces tighter upper bounds than the separator-based model, while CUT sometimes finds competitive incumbents via lazy separator cuts.  This complementarity motivates reporting the best results across both formulations.

\subsubsection{Best combined results}

Table~\ref{tab:mip_best} reports the best incumbent (Obj), the tightest upper bound (Best UB), and the resulting optimality gap obtained by taking the best values across all eight configurations.  In particular, the combined gap is
\[
\frac{\min_c UB^c - \max_c \mathrm{Obj}^c}{\min_c UB^c}\times 100\%,
\]
where $c$ ranges over all configurations that produced a finite bound.  
We compare with~\citet{marzo2022} by computing their best combined gap from their best incumbent and tightest upper bound across all four of their configurations, using the same formula.

\begin{table}[ht!]
\centering
\small
\caption{Best combined MIP results across all eight configurations under a total 3{,}600-second budget. \emph{Obj} and \emph{Best UB} are the best incumbent and tightest upper bound observed across both formulations and all four settings. \emph{Best Gap} is computed from these values. Positive $\mathrm{GapImp}$ values favor our approach relative to the best gap reported by~\citet{marzo2022}.  Instances marked with~$*$ are certified optimal by our MIP runs; reported gaps use the bounds produced by the compared generic \LIP{} methods and do not incorporate external hypercube-specific optimality results.}
\label{tab:mip_best}
\setlength{\tabcolsep}{3pt}
\renewcommand{\arraystretch}{1.05}
\begin{tabular}{@{}lrrrr@{\hspace{4mm}}lrrrr@{}}
\toprule
Instance & Obj & UB & Gap & GapImp & Instance & Obj & UB & Gap & GapImp \\
\midrule
\texttt{7-cube} & 51 & 58 & 12.1 & +12.2 & \texttt{ba.1000.10.0} & 319 & 516 & 38.2 & +9.2 \\
\texttt{8-cube} & 94 & 128 & 26.6 & +10.1 & \texttt{ba.1000.10.1} & 311 & 515 & 39.6 & +6.1 \\
\texttt{9-cube} & 174 & 271 & 35.8 & +7.9 & \texttt{ba.1000.10.2} & 313 & 513 & 39.0 & +8.5 \\
\texttt{Rand\_200\_796} & 87 & 96 & 9.4 & +5.5 & \texttt{ba.1000.10.3} & 314 & 519 & 39.5 & +1.0 \\
\texttt{Rand\_200\_3184} & 38 & 56 & 32.1 & +14.6 & \texttt{ba.1000.10.4} & 303 & 513 & 40.9 & +6.2 \\
\texttt{Rand\_200\_12139} & 12 & 61 & 80.3 & $-8.9$ & \texttt{ba.1000.3.0} & 321 & 675 & 52.4 & +10.2 \\
\texttt{Rand\_300\_1644} & 106 & 148 & 28.4 & +3.8 & \texttt{ba.1000.3.1} & 331 & 682 & 51.5 & +11.1 \\
\texttt{Rand\_300\_7026} & 42 & 101 & 58.4 & +2.0 & \texttt{ba.1000.3.2} & 329 & 681 & 51.7 & +13.8 \\
\texttt{Rand\_300\_27209} & 12 & 105 & 88.6 & $-0.5$ & \texttt{ba.1000.3.3} & 329 & 685 & 52.0 & +12.7 \\
\texttt{Toro\_10\_10}$^{*}$ & 59 & 59 & 0.0 & +3.3 & \texttt{ba.1000.3.4} & 328 & 682 & 51.9 & +12.4 \\
\texttt{Toro\_20\_20}$^{*}$ & 259 & 259 & 0.0 & +1.1 & \texttt{yeast} & 345 & 523 & 34.0 & +9.8 \\
\texttt{Toro\_23\_23}$^{*}$ & 344 & 344 & 0.0 & +1.4 &  & & & &  \\
\bottomrule
\end{tabular}
\end{table}

Table~\ref{tab:mip_best} confirms that the two exact formulations are strongly complementary.  Three toroidal instances are solved to prove optimality: \texttt{Toro\_10\_10} and \texttt{Toro\_20\_20} are closed by the flow formulation alone, while \texttt{Toro\_23\_23} is closed by the flow formulation under multiple configurations.  Across all 23 instances, the best combined gap ranges from 0.0\% (optimal) to 88.6\%, with an average of 37.5\%.

The comparison with~\citet{marzo2022} is favorable.  On all 23 instances, our best combined gap is strictly better on 21 instances and worse on only 2 instances (\texttt{Rand\_200\_12139}, $\mathrm{GapImp}=-8.9$~pp; \texttt{Rand\_300\_27209}, $\mathrm{GapImp}=-0.5$~pp).  The average $\mathrm{GapImp}$ across all 23 instances is $+6.7$ percentage points in our favor.

From the primal incumbent perspective, the exact phase continues to strengthen the heuristic solutions.  The best incumbent on the 9-cube reaches 174 (up from the heuristic value of 162), and the known optimum of 51 is matched on the 7-cube.  The hypercube incumbents can also be measured against the specialized snake-in-the-box literature: the 8-cube optimum is 99 vertices~\citep{ostergard2015}, against our 94, and a recent census of snake records reports a 192-vertex induced path in the 9-cube~\citep{orland2026}, against our 174.  Those values come from exhaustive or highly tuned hypercube-specific searches, so they are not direct competitors of a generic \LIP{} framework, but they place our incumbents within 5.1\% and 9.4\% of the best known values.  On the yeast network, the flow formulation raises the incumbent from the heuristic value of 282 to 345, while simultaneously producing a finite upper bound of 523, reducing the optimality gap from 43.8\% of~\citet{marzo2022} to 34.0\%.  On the BA~($d=3$) instances the largest gain is $+31$ on \texttt{ba.1000.3.1} (299 to 331 via FLOW+H).  These results support the intended division of labor: the heuristic supplies strong starting solutions quickly, and the MIP formulations then improve them, tighten bounds, and sometimes certify optimality.

\subsection{End-to-end comparison with the formulations of the literature}\label{subsec:litcomp}

\begin{figure}[ht!]
\centering
\begin{tikzpicture}[x=1cm,y=1cm]
  \draw[black!14] (0,0.000) -- (11.780,0.000);
  \node[left,font=\scriptsize] at (-0.04,0.000) {0};
  \draw[black!14] (0,0.713) -- (11.780,0.713);
  \node[left,font=\scriptsize] at (-0.04,0.713) {25};
  \draw[black!14] (0,1.425) -- (11.780,1.425);
  \node[left,font=\scriptsize] at (-0.04,1.425) {50};
  \draw[black!14] (0,2.138) -- (11.780,2.138);
  \node[left,font=\scriptsize] at (-0.04,2.138) {75};
  \draw[black!14] (0,2.850) -- (11.780,2.850);
  \node[left,font=\scriptsize] at (-0.04,2.850) {100};
  \draw[black!50] (0,0) -- (0,3.070);
  \node[rotate=90,font=\scriptsize,anchor=south] at (-0.58,1.425) {mean gap (\%)};
  \fill[black!8] (0.000,0) rectangle (0.300,2.123);
  \draw[black!45,line width=0.2pt] (0.000,0) rectangle (0.300,2.123);
  \fill[black!28] (0.300,0) rectangle (0.600,0.989);
  \draw[black!45,line width=0.2pt] (0.300,0) rectangle (0.600,0.989);
  \fill[black!48] (0.600,0) rectangle (0.900,0.949);
  \draw[black!45,line width=0.2pt] (0.600,0) rectangle (0.900,0.949);
  \fill[black!68] (0.900,0) rectangle (1.200,0.960);
  \draw[black!45,line width=0.2pt] (0.900,0) rectangle (1.200,0.960);
  \fill[black!92] (1.200,0) rectangle (1.500,0.707);
  \draw[black!45,line width=0.2pt] (1.200,0) rectangle (1.500,0.707);
  \node[font=\tiny,anchor=south,inner sep=0.7pt] at (1.350,0.707) {\textbf{25}};
  \node[font=\scriptsize,anchor=north] at (0.750,-0.04) {Hypercube};
  \fill[black!8] (2.040,0) rectangle (2.340,2.474);
  \draw[black!45,line width=0.2pt] (2.040,0) rectangle (2.340,2.474);
  \fill[black!28] (2.340,0) rectangle (2.640,1.770);
  \draw[black!45,line width=0.2pt] (2.340,0) rectangle (2.640,1.770);
  \fill[black!48] (2.640,0) rectangle (2.940,1.508);
  \draw[black!45,line width=0.2pt] (2.640,0) rectangle (2.940,1.508);
  \fill[black!68] (2.940,0) rectangle (3.240,1.473);
  \draw[black!45,line width=0.2pt] (2.940,0) rectangle (3.240,1.473);
  \fill[black!92] (3.240,0) rectangle (3.540,1.411);
  \draw[black!45,line width=0.2pt] (3.240,0) rectangle (3.540,1.411);
  \node[font=\tiny,anchor=south,inner sep=0.7pt] at (3.390,1.411) {\textbf{50}};
  \node[font=\scriptsize,anchor=north] at (2.790,-0.04) {Random};
  \fill[black!8] (4.080,0) rectangle (4.380,2.086);
  \draw[black!45,line width=0.2pt] (4.080,0) rectangle (4.380,2.086);
  \fill[black!28] (4.380,0) rectangle (4.680,0.100);
  \draw[black!45,line width=0.2pt] (4.380,0) rectangle (4.680,0.100);
  \fill[black!48] (4.680,0) rectangle (4.980,0.074);
  \draw[black!45,line width=0.2pt] (4.680,0) rectangle (4.980,0.074);
  \fill[black!68] (4.980,0) rectangle (5.280,0.009);
  \draw[black!45,line width=0.2pt] (4.980,0) rectangle (5.280,0.009);
  \fill[black!92] (5.280,0) rectangle (5.580,0.000);
  \draw[black!45,line width=0.2pt] (5.280,0) rectangle (5.580,0.000);
  \node[font=\tiny,anchor=south,inner sep=0.7pt] at (5.430,0.000) {\textbf{0}};
  \node[font=\scriptsize,anchor=north] at (4.830,-0.04) {Toroidal};
  \fill[black!8] (6.120,0) rectangle (6.420,2.753);
  \draw[black!45,line width=0.2pt] (6.120,0) rectangle (6.420,2.753);
  \fill[black!28] (6.420,0) rectangle (6.720,1.616);
  \draw[black!45,line width=0.2pt] (6.420,0) rectangle (6.720,1.616);
  \fill[black!48] (6.720,0) rectangle (7.020,1.362);
  \draw[black!45,line width=0.2pt] (6.720,0) rectangle (7.020,1.362);
  \fill[black!68] (7.020,0) rectangle (7.320,1.177);
  \draw[black!45,line width=0.2pt] (7.020,0) rectangle (7.320,1.177);
  \fill[black!92] (7.320,0) rectangle (7.620,1.123);
  \draw[black!45,line width=0.2pt] (7.320,0) rectangle (7.620,1.123);
  \node[font=\tiny,anchor=south,inner sep=0.7pt] at (7.470,1.123) {\textbf{39}};
  \node[font=\scriptsize,anchor=north] at (6.870,-0.04) {BA ($d{=}10$)};
  \fill[black!8] (8.160,0) rectangle (8.460,2.816);
  \draw[black!45,line width=0.2pt] (8.160,0) rectangle (8.460,2.816);
  \fill[black!28] (8.460,0) rectangle (8.760,1.992);
  \draw[black!45,line width=0.2pt] (8.460,0) rectangle (8.760,1.992);
  \fill[black!48] (8.760,0) rectangle (9.060,2.026);
  \draw[black!45,line width=0.2pt] (8.760,0) rectangle (9.060,2.026);
  \fill[black!68] (9.060,0) rectangle (9.360,1.624);
  \draw[black!45,line width=0.2pt] (9.060,0) rectangle (9.360,1.624);
  \fill[black!92] (9.360,0) rectangle (9.660,1.479);
  \draw[black!45,line width=0.2pt] (9.360,0) rectangle (9.660,1.479);
  \node[font=\tiny,anchor=south,inner sep=0.7pt] at (9.510,1.479) {\textbf{52}};
  \node[font=\scriptsize,anchor=north] at (8.910,-0.04) {BA ($d{=}3$)};
  \fill[black!8] (10.200,0) rectangle (10.500,2.836);
  \draw[black!45,line width=0.2pt] (10.200,0) rectangle (10.500,2.836);
  \node[font=\tiny,anchor=south,inner sep=0.4pt] at (10.650,0.01) {$\times$};
  \fill[black!48] (10.800,0) rectangle (11.100,0.801);
  \draw[black!45,line width=0.2pt] (10.800,0) rectangle (11.100,0.801);
  \fill[black!68] (11.100,0) rectangle (11.400,0.656);
  \draw[black!45,line width=0.2pt] (11.100,0) rectangle (11.400,0.656);
  \fill[black!92] (11.400,0) rectangle (11.700,0.969);
  \draw[black!45,line width=0.2pt] (11.400,0) rectangle (11.700,0.969);
  \node[font=\tiny,anchor=south,inner sep=0.7pt] at (11.550,0.969) {\textbf{34}};
  \node[font=\scriptsize,anchor=north] at (10.950,-0.04) {\texttt{yeast}};
  \draw[black!50] (0,0) -- (11.780,0);
  \fill[black!8] (0.250,3.350) rectangle (0.510,3.540);
  \draw[black!45,line width=0.2pt] (0.250,3.350) rectangle (0.510,3.540);
  \node[right,font=\scriptsize,inner sep=2pt] at (0.510,3.445) {IP3c};
  \fill[black!28] (2.300,3.350) rectangle (2.560,3.540);
  \draw[black!45,line width=0.2pt] (2.300,3.350) rectangle (2.560,3.540);
  \node[right,font=\scriptsize,inner sep=2pt] at (2.560,3.445) {B\"okler};
  \fill[black!48] (4.350,3.350) rectangle (4.610,3.540);
  \draw[black!45,line width=0.2pt] (4.350,3.350) rectangle (4.610,3.540);
  \node[right,font=\scriptsize,inner sep=2pt] at (4.610,3.445) {\textsc{cut}};
  \fill[black!68] (6.400,3.350) rectangle (6.660,3.540);
  \draw[black!45,line width=0.2pt] (6.400,3.350) rectangle (6.660,3.540);
  \node[right,font=\scriptsize,inner sep=2pt] at (6.660,3.445) {\textsc{cec}};
  \fill[black!92] (8.450,3.350) rectangle (8.710,3.540);
  \draw[black!45,line width=0.2pt] (8.450,3.350) rectangle (8.710,3.540);
  \node[right,font=\scriptsize,inner sep=2pt] at (8.710,3.445) {Ours};
\end{tikzpicture}
\caption{Mean optimality gap by instance family after 3{,}600 seconds, for the four re-implemented literature formulations and for the best of our two models (labels give our value). Lower is better; $\times$ marks a formulation that produced no feasible solution.}
\label{fig:litcomp}
\end{figure}
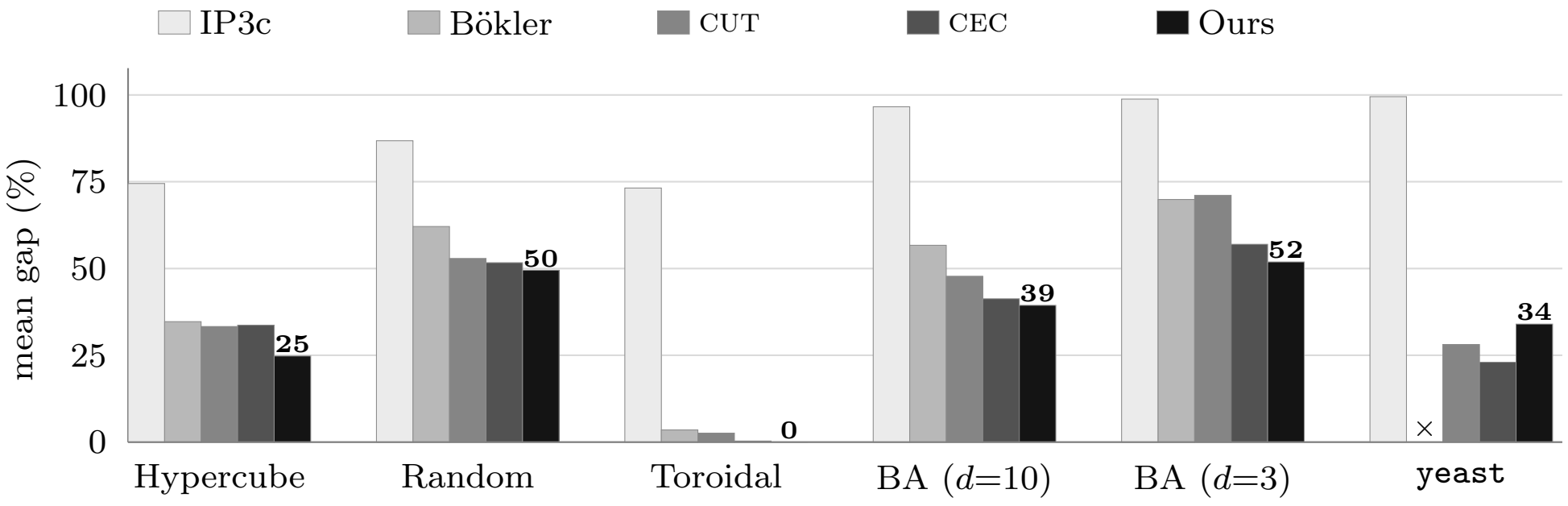

We re-implemented four literature formulations on our own code base: the position-indexed model IP3c of~\citet{matsypura2019}, solved with the iterative horizon scheme of those authors; the cut model of~\citet{bokler2020} in the node-variable variant they report as strongest; and the cycle-elimination (\textsc{cec}) and cutset (\textsc{cut}) models of~\citet{marzo2022}.  The two further models of~\citet{matsypura2019} and their symmetry-breaking inequalities are not restated in any openly accessible source, so we do not reproduce them.  All six models, these four plus ours, run on the same hardware, budget, and Gurobi settings, with objectives reported in vertices since~\citet{bokler2020} maximize edges.  Every implementation was validated against exhaustive enumeration on small graphs and cross-checked for consistency on larger ones.  One caveat on scope: our reported values are the best over the eight configurations of Section~\ref{subsec:mipexp}, which include the heuristic warm start, whereas the literature models are run as published, without it.  The comparison therefore evaluates complete end-to-end solution methods rather than isolating formulation strength; the factorial design of Section~\ref{subsec:mipexp} separates the warm-start effect for our own models.  We note that these re-implementations are \emph{stronger} than the values published by~\citet{marzo2022}: on the 23 instances they return a longer induced path than the best of that paper's four reported configurations on 16 instances, are equal on six, and are shorter on one, for a mean change of $+22$ vertices.  We attribute this mainly to the intervening change in hardware and solver (those experiments used a single thread of an earlier Gurobi release) rather than to the implementations themselves, and we therefore make no claim about the original code.  The comparison below is consequently against a strengthened rather than a weakened baseline.  Figure~\ref{fig:litcomp} summarizes the outcome by family.

The ordering is the same in every family.  IP3c is never competitive: its mean gap is 88.7\%, and on the largest instances its bound never improves on the trivial value~$n$, the behavior predicted by its linear programming relaxation, which equals the horizon irrespective of the graph and hence has an unbounded integrality gap.  The vertex- and edge-based models are far stronger, averaging 50.9\% (B\"okler), 45.5\% (\textsc{cut}) and 40.3\% (\textsc{cec}).  Our complete solution approach averages 37.5\%, achieves the strictly smallest gap of all five on 19 of 23 instances, and ties for smallest on two more; measured by incumbent quality it returns a strictly longer path than every literature model on 14 instances, by as much as $+52$ vertices on \texttt{ba.1000.3.0}.  Only three instances are closed to proven optimality by any of the five methods compared in Figure~\ref{fig:litcomp}, all toroidal: ours closes all three, \textsc{cec} two, the rest none.

On the two remaining instances, \texttt{yeast} and \texttt{Rand\_200\_3184}, \textsc{cec} attains the smallest gap.  The cutset model is also unstable without a warm start: on \texttt{ba.1000.3.4} it ends with an incumbent of 3 vertices while \textsc{cec} reaches 292, consistent with the warm-start benefit reported in Section~\ref{subsec:mipexp}.  Per-instance results for all 92 runs, together with the solver logs, are available in the public repository listed in Section~\ref{sec:background}.

\subsection{Results on an extended test bed}\label{subsec:extended}

The 23 benchmark instances form the hard-to-solve extended test set of~\citet{marzo2022}, but they span only four synthetic families and one real network. To test breadth, we generated 44 further instances across eight families: Erd\H{o}s--R\'enyi graphs at three densities, Watts--Strogatz small-world graphs, random geometric graphs, random regular graphs, planar grids, hypercubes, random trees, and connected caveman graphs. Several were chosen to match the settings of Section~\ref{sec:intro}: random geometric graphs model the wireless networks behind the vulnerability interpretation, hypercubes extend the snake-in-the-box setting, and random regular graphs provide a natural test family for the regular-degree regime underlying the runtime analysis of Theorem~\ref{thm:heuristic_complexity}. Every instance is generated from an explicit integer seed, so the test bed is reproducible exactly; the generator and a manifest recording the size and density of each instance are in the public repository. We ran the strongest configuration of each model, CUT+H+V and FLOW+H+V, under the same 3{,}600-second budget.

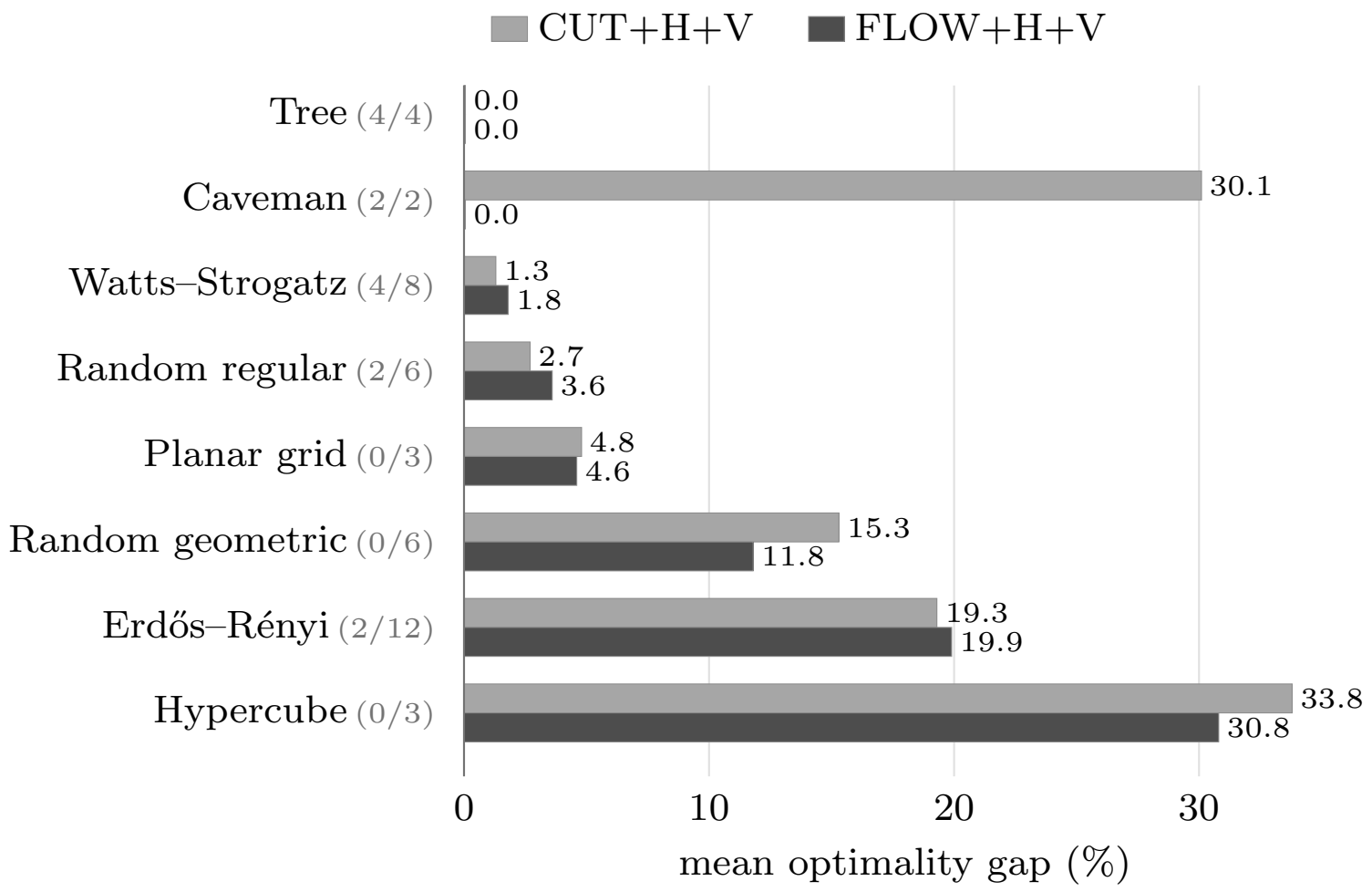
\begin{figure}[ht!]
\centering
\begin{tikzpicture}[x=1cm,y=1cm]
  \draw[black!12] (0.000,-0.05) -- (0.000,4.960);
  \node[below,font=\scriptsize] at (0.000,-0.05) {0};
  \draw[black!12] (1.778,-0.05) -- (1.778,4.960);
  \node[below,font=\scriptsize] at (1.778,-0.05) {10};
  \draw[black!12] (3.556,-0.05) -- (3.556,4.960);
  \node[below,font=\scriptsize] at (3.556,-0.05) {20};
  \draw[black!12] (5.333,-0.05) -- (5.333,4.960);
  \node[below,font=\scriptsize] at (5.333,-0.05) {30};
  \node[below,font=\scriptsize] at (3.200,-0.42) {mean optimality gap (\%)};
  \fill[black!35] (0,4.750) rectangle (0.010,4.960);
  \draw[black!45,line width=0.2pt] (0,4.750) rectangle (0.010,4.960);
  \node[right,font=\tiny,inner sep=1.5pt] at (0.010,4.855) {0.0};
  \fill[black!70] (0,4.540) rectangle (0.010,4.750);
  \draw[black!45,line width=0.2pt] (0,4.540) rectangle (0.010,4.750);
  \node[right,font=\tiny,inner sep=1.5pt] at (0.010,4.645) {0.0};
  \node[left,font=\scriptsize] at (-0.07,4.750) {Tree\,\textcolor{black!55}{\tiny(4/4)}};
  \fill[black!35] (0,4.130) rectangle (5.351,4.340);
  \draw[black!45,line width=0.2pt] (0,4.130) rectangle (5.351,4.340);
  \node[right,font=\tiny,inner sep=1.5pt] at (5.351,4.235) {30.1};
  \fill[black!70] (0,3.920) rectangle (0.010,4.130);
  \draw[black!45,line width=0.2pt] (0,3.920) rectangle (0.010,4.130);
  \node[right,font=\tiny,inner sep=1.5pt] at (0.010,4.025) {0.0};
  \node[left,font=\scriptsize] at (-0.07,4.130) {Caveman\,\textcolor{black!55}{\tiny(2/2)}};
  \fill[black!35] (0,3.510) rectangle (0.231,3.720);
  \draw[black!45,line width=0.2pt] (0,3.510) rectangle (0.231,3.720);
  \node[right,font=\tiny,inner sep=1.5pt] at (0.231,3.615) {1.3};
  \fill[black!70] (0,3.300) rectangle (0.320,3.510);
  \draw[black!45,line width=0.2pt] (0,3.300) rectangle (0.320,3.510);
  \node[right,font=\tiny,inner sep=1.5pt] at (0.320,3.405) {1.8};
  \node[left,font=\scriptsize] at (-0.07,3.510) {Watts--Strogatz\,\textcolor{black!55}{\tiny(4/8)}};
  \fill[black!35] (0,2.890) rectangle (0.480,3.100);
  \draw[black!45,line width=0.2pt] (0,2.890) rectangle (0.480,3.100);
  \node[right,font=\tiny,inner sep=1.5pt] at (0.480,2.995) {2.7};
  \fill[black!70] (0,2.680) rectangle (0.640,2.890);
  \draw[black!45,line width=0.2pt] (0,2.680) rectangle (0.640,2.890);
  \node[right,font=\tiny,inner sep=1.5pt] at (0.640,2.785) {3.6};
  \node[left,font=\scriptsize] at (-0.07,2.890) {Random regular\,\textcolor{black!55}{\tiny(2/6)}};
  \fill[black!35] (0,2.270) rectangle (0.853,2.480);
  \draw[black!45,line width=0.2pt] (0,2.270) rectangle (0.853,2.480);
  \node[right,font=\tiny,inner sep=1.5pt] at (0.853,2.375) {4.8};
  \fill[black!70] (0,2.060) rectangle (0.818,2.270);
  \draw[black!45,line width=0.2pt] (0,2.060) rectangle (0.818,2.270);
  \node[right,font=\tiny,inner sep=1.5pt] at (0.818,2.165) {4.6};
  \node[left,font=\scriptsize] at (-0.07,2.270) {Planar grid\,\textcolor{black!55}{\tiny(0/3)}};
  \fill[black!35] (0,1.650) rectangle (2.720,1.860);
  \draw[black!45,line width=0.2pt] (0,1.650) rectangle (2.720,1.860);
  \node[right,font=\tiny,inner sep=1.5pt] at (2.720,1.755) {15.3};
  \fill[black!70] (0,1.440) rectangle (2.098,1.650);
  \draw[black!45,line width=0.2pt] (0,1.440) rectangle (2.098,1.650);
  \node[right,font=\tiny,inner sep=1.5pt] at (2.098,1.545) {11.8};
  \node[left,font=\scriptsize] at (-0.07,1.650) {Random geometric\,\textcolor{black!55}{\tiny(0/6)}};
  \fill[black!35] (0,1.030) rectangle (3.431,1.240);
  \draw[black!45,line width=0.2pt] (0,1.030) rectangle (3.431,1.240);
  \node[right,font=\tiny,inner sep=1.5pt] at (3.431,1.135) {19.3};
  \fill[black!70] (0,0.820) rectangle (3.538,1.030);
  \draw[black!45,line width=0.2pt] (0,0.820) rectangle (3.538,1.030);
  \node[right,font=\tiny,inner sep=1.5pt] at (3.538,0.925) {19.9};
  \node[left,font=\scriptsize] at (-0.07,1.030) {Erd\H{o}s--R\'enyi\,\textcolor{black!55}{\tiny(2/12)}};
  \fill[black!35] (0,0.410) rectangle (6.009,0.620);
  \draw[black!45,line width=0.2pt] (0,0.410) rectangle (6.009,0.620);
  \node[right,font=\tiny,inner sep=1.5pt] at (6.009,0.515) {33.8};
  \fill[black!70] (0,0.200) rectangle (5.476,0.410);
  \draw[black!45,line width=0.2pt] (0,0.200) rectangle (5.476,0.410);
  \node[right,font=\tiny,inner sep=1.5pt] at (5.476,0.305) {30.8};
  \node[left,font=\scriptsize] at (-0.07,0.410) {Hypercube\,\textcolor{black!55}{\tiny(0/3)}};
  \draw[black!55] (0,-0.05) -- (0,4.960);
  \fill[black!35] (0.200,5.280) rectangle (0.460,5.460);
  \draw[black!45,line width=0.2pt] (0.200,5.280) rectangle (0.460,5.460);
  \node[right,font=\scriptsize,inner sep=2pt] at (0.460,5.370) {CUT+H+V};
  \fill[black!70] (2.500,5.280) rectangle (2.760,5.460);
  \draw[black!45,line width=0.2pt] (2.500,5.280) rectangle (2.760,5.460);
  \node[right,font=\scriptsize,inner sep=2pt] at (2.760,5.370) {FLOW+H+V};
\end{tikzpicture}
\caption{Mean optimality gap, computed as $(UB-\mathrm{Obj})/UB$ as elsewhere in the paper, by family on the extended test bed under a 3{,}600-second budget, for the strongest configuration of each model. Parenthesized counts give the instances per family closed to proven optimality by the better model.}
\label{fig:extended}
\end{figure}

Figure~\ref{fig:extended} reports the outcome. Taking the better of the two models on each instance, 14 of the 44 instances are solved to proven optimality and the mean gap is 9.6\%, against 37.5\% on the deliberately hard benchmark set. The gradient across families is orderly and matches the analysis of Section~\ref{subsec:guarantees}. Trees and caveman graphs are closed completely, the former because \LIP{} coincides there with the longest path problem. Small-world and random regular graphs follow at 1.3\% and 2.7\%, and planar grids at 4.1\% despite none being closed. The difficulty then rises through random geometric graphs (11.8\%) and Erd\H{o}s--R\'enyi graphs (18.6\%) as density grows, consistent with the dense regime of Section~\ref{subsec:guarantees}, while hypercubes (29.9\%) remain the hardest family here as in the benchmark; they are sparse but highly symmetric, illustrating the second failure regime.

The two models remain complementary on this broader set. The flow formulation is far stronger on caveman graphs, where it closes both instances while the separator model averages a 30.1\% gap, and it also leads on random geometric graphs (11.8\% versus 15.3\%) and hypercubes (30.8\% versus 33.8\%). The separator model is slightly ahead on small-world and random regular graphs. All 88 runs returned solutions that were verified to be induced paths.

\subsection{Results on the test bed of Matsypura et al.\ (2019)}\label{subsec:ejor}

Finally, we evaluate all six models on the test bed of \citet{matsypura2019}, which complements the preceding experiments with real-world data: 24 real networks (seven classic social and literary networks and seventeen movie character networks), each prepared from public sources and verified to match the sizes reported in that paper, together with regenerated versions of its four random Barab\'asi--Albert classes (120 instances; the class parameters reproduce the reported average edge counts exactly, and the generating seeds are published in our repository).  All models run under the same 3{,}600-second budget as elsewhere; our two models use the 360-second heuristic warm start, and the literature models run as published.

\begin{table}[ht!]
\centering
\small
\caption{Results on the 144 instances of the \citet{matsypura2019} test bed.  ``Closed'' counts instances solved to proven optimality.  The six residual B\"okler gaps are numerical artifacts below $2\times10^{-5}$\,\%, an effect of that model's continuous edge variables.}
\label{tab:ejor}
\setlength{\tabcolsep}{6pt}
\renewcommand{\arraystretch}{1.05}
\begin{tabular}{lrrr}
\toprule
Model & Closed & Mean time (s) & Max time (s) \\
\midrule
CUT+H+V (ours)  & 144/144 & 0.8 & 11 \\
FLOW+H+V (ours) & 144/144 & 1.3 & 52 \\
\textsc{cec}    & 144/144 & 0.2 & 4 \\
\textsc{cut}    & 144/144 & 0.2 & 5 \\
B\"okler        & 138/144 & 2.2 & 95 \\
IP3c            & 140/144 & 453.3 & 3{,}602 \\
\bottomrule
\end{tabular}
\end{table}

Table~\ref{tab:ejor} summarizes the outcome.  Both of our models close all 144 instances to proven optimality, in 0.8 seconds on average for the separator model and 1.3 for the flow model, and every returned path was verified to be induced.  The cutset and cycle-elimination models of \citet{marzo2022} are equally reliable here and slightly faster on these small instances, while IP3c times out on four instances (\texttt{anna}, \texttt{dolphins}, and two BA(40) graphs); on each of them its incumbent equals the optimal value but its bound never improves on the trivial value~$n$, the same relaxation weakness observed in Section~\ref{subsec:litcomp}.  Two external checks validate the whole pipeline.  First, our proven optima coincide with every optimal value reported by \citet{matsypura2019} on the instances that study solved.  Second, on \texttt{dolphins}, which their eight-hour runs left open with an unproven incumbent of~24, both of our models prove that 24 is optimal in under five seconds.

\section{Conclusion}\label{sec:conclusion}

We studied the longest induced path problem through three interconnected lenses: approximation hardness, primal heuristics, and exact mixed-integer optimization. The hardness result clarifies that \LIP{} is already difficult to approximate even on bipartite graphs, which motivates investing in strong primal methods and exact optimization rather than relying on approximation algorithms. We therefore developed a multi-strategy heuristic, with a polynomial-time core augmented by time-limited post-processing, that is fast, robust across benchmark families, and a strong warm-start generator.

We then used that heuristic to drive two exact formulations: a separator-based branch-and-cut model and a compact flow-based model, each tested under four settings in a factorial design that isolates the contributions of the heuristic warm start and the valid inequalities. These formulations play complementary roles. The heuristic improves G-HLIPP on 21 of the 23 challenging benchmark instances from~\citet{marzo2022}, and the best gap obtained across both MIP formulations improves the best combined gap of~\citet{marzo2022} on 21 of 23 instances, with an average improvement of 6.7 percentage points. Three toroidal instances are solved to optimality.

Several directions remain open. On the exact side, it would be natural to investigate stronger formulations that combine separator and flow information more tightly, as well as additional classes of valid inequalities and cut-selection policies. On the heuristic side, richer restart policies, adaptive portfolios, and learning-assisted guidance appear promising. More broadly, \LIP{} remains a useful test bed for understanding how hardness results, primal heuristics, and exact optimization can be designed to reinforce one another in computational graph optimization.

\bibliographystyle{plainnat}
\bibliography{longest_path_updated_11}

\newpage
\appendix

\section{Heuristic Post-Processing Details}\label{app:postprocess}

After Algorithm~\ref{alg:heuristic} completes its main loop, remaining wall-clock budget is used for two optional post-processing phases targeting graph structures where the core heuristic may reach local optima.  Both are monotone: the incumbent is replaced only by a strictly longer verified induced path, so post-processing never degrades the solution.

\paragraph{Time-budget allocation.}
When $G$ is bipartite, the main loop is capped at 50\% of the total wall-clock budget, and a stagnation rule terminates it early if no improvement is found for 150 consecutive start vertices.  The remaining time is redirected to the bipartite-aware DFS trials described below.

\paragraph{Bipartite-aware DFS trials.}

When $G$ is bipartite, we exploit color-class alternation with a dedicated randomized DFS search.

\paragraph{Anti-future scoring.}
Standard look-ahead scoring selects the candidate with the most future continuations, which on regular bipartite graphs such as hypercubes and even-by-even toroidal grids steers the search into the same high-degree regions.  We therefore adopt an \emph{anti-future} score: for each eligible candidate $w \in \mathcal{E}(P) \cap R$, define
\[
  \phi(w) \;=\; \bigl|\bigl\{z \in N(w) \cap L : z \notin V(P \circ w),\;
    N(z) \cap V_{\mathrm{int}}(P) = \emptyset \bigr\}\bigr|,
\]
where $V_{\mathrm{int}}(P) = \{v_1, \ldots, v_{k-1}\}$ is the path interior.  The anti-future score is $-\phi(w) + \eta U$ ($U \sim \mathrm{Uniform}[0,1]$), forcing the search into sparsely connected corridors that standard scoring never visits.

\paragraph{DFS trial structure.}
Each trial performs a depth-first extension with backtracking budget $B_{\mathrm{bp}} \in [3000, 7000]$; about 75\% of trials use anti-future scoring and 25\% noisy-future scoring for diversity.  Start vertices cycle through~$V$ until the time budget is exhausted.

\paragraph{CP-SAT post-processing for dense graphs.}

For dense graphs ($n \le 250$, edge density $> 0.4$), we apply a constraint programming step using CP-SAT~\citep{ortools2025}.

\paragraph{CP-SAT formulation.}
Given an incumbent of length~$k$, we ask whether an induced path of length $k' = k + 1$ exists.  We introduce
$k'$ integer variables $p_0, p_1, \ldots, p_{k'-1}$, each with
domain $\{0, \ldots, n-1\}$, representing the sequence of vertices
on the path.
\begin{enumerate}[label=(\roman*),leftmargin=*]
  \item \textbf{All-different.} $\textsc{AllDifferent}(p_0, \ldots, p_{k'-1})$.
  \item \textbf{Adjacency.} For each consecutive pair $(p_i, p_{i+1})$, a table
    constraint (allowed assignments) restricts the pair to the set
    of directed arcs
    $\mathcal{A} = \{(u,v) : \{u,v\} \in E\} \cup \{(v,u) : \{u,v\} \in E\}$.
  \item \textbf{Induced constraint.} For each non-consecutive pair $(p_i, p_j)$
    with $|i - j| \ge 2$, a table constraint (forbidden assignments) forbids the
    pair from taking any value in~$\mathcal{A}$.
\end{enumerate}
The model is warm-started with a hint derived from the current heuristic
incumbent.

If the solver finds a feasible solution (i.e., an induced path of
length $k' = k + 1$), the result is verified independently, the
incumbent is updated, and the process repeats with $k' \leftarrow
k' + 1$.  The procedure terminates when the solver certifies
infeasibility, times out, or the remaining wall-clock budget falls
below a threshold.

\paragraph{Activation conditions.}
The CP-SAT post-processing is activated only when all of the following
conditions hold: (i)~the edge density exceeds~$0.4$, (ii)~$n \le 250$
(to avoid excessive memory from the table constraints), (iii)~at least
five seconds of wall-clock time remain, and (iv)~the current incumbent
is not Hamiltonian.  When the \texttt{ortools} package is not installed,
this phase is silently skipped.

\section{Heuristic Parameter Table}\label{app:params}

\begin{table}[ht!]
\centering
\small
\caption{Summary of heuristic parameters.}
\label{tab:heuristic_params}
\setlength{\tabcolsep}{3.5pt}
\renewcommand{\arraystretch}{1.15}
\begin{tabular}{lll}
\toprule
Parameter & Description & Value \\
\midrule
\multicolumn{3}{l}{\emph{Main loop (Algorithm~\ref{alg:heuristic})}} \\
$S$ & Number of scoring functions & 3 \\
$B$ & Backtracking budget (\textsc{BacktrackExtend}) & 5\,000 \\
$R$ & Number of deep restarts & 20 \\
$B'$ & Per-restart backtracking budget & 500 \\
$\eta$ & Noise parameter for randomized scoring & 0.5 \\
\midrule
\multicolumn{3}{l}{\emph{Time management (bipartite graphs)}} \\
-- & Main-loop cap (\% of total budget) & 50\% \\
-- & Stagnation threshold (consecutive starts) & 150 \\
\midrule
\multicolumn{3}{l}{\emph{Bipartite-aware DFS trials (Appendix~\ref{app:postprocess})}} \\
$B_{\mathrm{bp}}$ & DFS backtracking budget per trial & 3\,000--7\,000 \\
-- & Anti-future / noisy-future trial split & 75\% / 25\% \\
\midrule
\multicolumn{3}{l}{\emph{CP-SAT post-processing (Appendix~\ref{app:postprocess})}} \\
-- & Minimum edge density & 0.4 \\
-- & Maximum vertex count & 250 \\
-- & Minimum remaining time & 5\,s \\
\midrule
\multicolumn{3}{l}{\emph{Budget}} \\
-- & Total heuristic wall-clock limit & 360\,s \\
-- & Total MIP + heuristic budget & 3\,600\,s \\
\bottomrule
\end{tabular}
\end{table}

\section{Heuristic Sensitivity Analysis}\label{app:heur_sens}

To isolate the contribution of the post-processing phases of Appendix~\ref{app:postprocess}, we compare the \emph{Base} configuration (core greedy-extension, backtracking, and deep restarts with the three scoring functions of Section~\ref{subsec:scoring}) against the \emph{Full} configuration, which adds the bipartite-aware search and CP-SAT polishing, both under the same 360-second limit.

Table~\ref{tab:heuristic_ablation} reports the incumbents produced by each configuration alongside the G-HLIPP values of~\citet{marzo2022}.  The ``Gain'' column records the improvement $\text{Full} - \text{Base}$.

\begin{table}[ht!]
\centering
\small
\caption{Heuristic sensitivity analysis: Base vs.\ Full configuration under a 360-second time limit.  Bold values indicate instances where the Full heuristic strictly improves over the Base.  The bottom row summarizes the win/tie/loss record against G-HLIPP.}
\label{tab:heuristic_ablation}
\setlength{\tabcolsep}{6pt}
\renewcommand{\arraystretch}{1.05}
\begin{tabular}{llrrrr}
\toprule
Class & Instance & Base & Full & G-HLIPP & Gain \\
\midrule
\multirow{3}{*}{Hypercube}
& \texttt{7-cube}   & 47  & \textbf{49}  & 48  & $+2$ \\
& \texttt{8-cube}   & 89  & \textbf{90}  & 84  & $+1$ \\
& \texttt{9-cube}   & 160 & \textbf{162} & 160 & $+2$ \\
\midrule
\multirow{6}{*}{Random}
& \texttt{Rand\_200\_796}   & 77  & 77  & 67  & $0$ \\
& \texttt{Rand\_200\_3184}  & 36  & 36  & 30  & $0$ \\
& \texttt{Rand\_200\_12139} & 11  & \textbf{12}  & 12  & $+1$ \\
& \texttt{Rand\_300\_1644}  & 100 & 100 & 82  & $0$ \\
& \texttt{Rand\_300\_7026}  & 42  & 42  & 33  & $0$ \\
& \texttt{Rand\_300\_27209} & 12  & 12  & 12  & $0$ \\
\midrule
\multirow{3}{*}{Toroidal}
& \texttt{Toro\_10\_10}  & 56  & \textbf{59}  & 54  & $+3$ \\
& \texttt{Toro\_20\_20}  & 238 & \textbf{257} & 213 & $+19$ \\
& \texttt{Toro\_23\_23}  & 320 & 320 & 282 & $0$ \\
\midrule
\multirow{5}{*}{BA ($d=10$)}
& \texttt{ba.1000.10.0} & 280 & 280 & 130 & $0$ \\
& \texttt{ba.1000.10.1} & 278 & 278 & 135 & $0$ \\
& \texttt{ba.1000.10.2} & 275 & 275 & 123 & $0$ \\
& \texttt{ba.1000.10.3} & 284 & 284 & 128 & $0$ \\
& \texttt{ba.1000.10.4} & 268 & 268 & 131 & $0$ \\
\midrule
\multirow{5}{*}{BA ($d=3$)}
& \texttt{ba.1000.3.0} & 290 & 290 & 252 & $0$ \\
& \texttt{ba.1000.3.1} & 299 & 299 & 253 & $0$ \\
& \texttt{ba.1000.3.2} & 297 & 297 & 234 & $0$ \\
& \texttt{ba.1000.3.3} & 296 & 296 & 241 & $0$ \\
& \texttt{ba.1000.3.4} & 294 & 294 & 243 & $0$ \\
\midrule
\multirow{1}{*}{Yeast}
& \texttt{yeast} & 282 & 282 & 188 & $0$ \\
\midrule
\multicolumn{2}{l}{vs.\ G-HLIPP} & 19W/2T/2L & 21W/2T/0L & -- & -- \\
\bottomrule
\end{tabular}
\end{table}

The Full heuristic improves the incumbent on 6 of the 23 instances, with gains concentrated on hypercubes (bipartite-aware DFS trials add 1--2 vertices each) and toroidal grids (up to $+19$ on \texttt{Toro\_20\_20}).  The dense random instance \texttt{Rand\_200\_12139} benefits from CP-SAT post-processing.  These targeted improvements eliminate the two instances where the Base configuration loses to G-HLIPP (\texttt{7-cube} and \texttt{Rand\_200\_12139}), yielding a final record of 21 wins, 2 ties, and 0 losses.

\section{\texorpdfstring{Proof of Remark~\ref{rem:symbreak_stronger}}{Proof of Remark 3}}\label{app:proof_remark}

We prove the claims in Remark~\ref{rem:symbreak_stronger}.

\begin{proof}
Fix \(u,v \in V\) with \(u<v\). Since \(t_u \le \sum_{w=0}^{v-1} t_w\), constraint~\eqref{eq:symbreak_stronger} implies
\[
s_v + t_u \le s_v + \sum_{w=0}^{v-1} t_w \le 1,
\]
and therefore implies~\eqref{eq:symbreak}.

The implication is strict in the LP relaxation. For example, assume \(n \ge 4\) and define
\[
s_2 = s_3 = \tfrac12,\qquad t_0 = t_1 = \tfrac12,
\]
with all remaining \(s\)- and \(t\)-variables equal to zero. Then every inequality in~\eqref{eq:symbreak} is satisfied, since each nonzero left-hand side equals \(\tfrac12+\tfrac12=1\). However, for \(v=2\), constraint~\eqref{eq:symbreak_stronger} becomes
\[
s_2 + t_0 + t_1 = \tfrac12 + \tfrac12 + \tfrac12 = \tfrac32 > 1,
\]
so~\eqref{eq:symbreak_stronger} is violated.

Finally, on binary solutions, the two families are equivalent. Indeed, if \(s_v=1\), then~\eqref{eq:symbreak_stronger} forces \(t_u=0\) for all \(u<v\), which is exactly~\eqref{eq:symbreak}. Conversely, if~\eqref{eq:symbreak} holds and \(s_v=1\), then \(t_u=0\) for all \(u<v\), so \(\sum_{u=0}^{v-1} t_u=0\), and~\eqref{eq:symbreak_stronger} follows. If \(s_v=0\), both families are trivially satisfied.

\end{proof}

\section{\texorpdfstring{Proof of Proposition~\ref{prop:formulation_correct} (Separator Formulation Correctness)}{Proof of Proposition 2 (Separator Formulation Correctness)}}\label{app:proof_sep}

We prove Proposition~\ref{prop:formulation_correct}.

\begin{proof}
To show correctness, we must prove two claims:

\begin{enumerate}[label=(\roman*),leftmargin=*]
    \item every integer feasible solution of~\eqref{eq:formulation} encodes an induced path in \(G\); and
    \item every induced path in \(G\) with at least two vertices can be encoded as an integer feasible solution of~\eqref{eq:formulation}.
\end{enumerate}

Once these two statements are established, correctness follows immediately for every graph with at least one edge, because such a graph always has a feasible induced path with at least two vertices.

\medskip
\noindent\emph{Claim (i): every integer feasible solution encodes an induced path.}

Let \((x,y,s,t)\) be an integer feasible solution and \(Y:=\{v\in V:y_v=1\}\).
By~\eqref{eq:one_start}--\eqref{eq:one_term}, there is exactly one start \(\sigma\) and one terminal \(\tau\), with \(\sigma\neq\tau\) (since \(s_\sigma+t_\sigma\le y_\sigma=1\) by~\eqref{eq:combined}).

\emph{Selected edges are exactly \(G[Y]\).}
If \(u\notin Y\), then \(y_u=s_u=t_u=0\), so~\eqref{eq:degree} gives \(x(\delta(u))=0\); hence every selected edge has both endpoints in~\(Y\).  Conversely, if \(\{u,v\}\in E\) with \(u,v\in Y\), then~\eqref{eq:induced} forces \(x_{uv}=1\).

\emph{Degree structure.}
By~\eqref{eq:degree}, each internal vertex \(u\in Y\setminus\{\sigma,\tau\}\) has \(x(\delta(u))=2\), while \(x(\delta(\sigma))=x(\delta(\tau))=1\).

\emph{Connectivity.}
Suppose \(G[Y]\) is disconnected, with \(a,b\in Y\) in different components.  Then \(C:=V\setminus Y\) is an \(a,b\)-separator, and~\eqref{eq:separator} gives \(2=y_a+y_b\le 1+\sum_{c\in C}y_c=1\), a contradiction.

Therefore, \(G[Y]\) is a connected graph with exactly two degree-1 vertices and all others of degree~2, i.e., a path.  Since the selected edges are exactly those of \(G[Y]\), the solution encodes an induced path.

\medskip
\noindent\emph{Claim (ii): every induced path with at least two vertices can be encoded feasibly.}

Let \(P=(v_1,\dots,v_k)\) be an induced path with \(k\ge 2\), reversed if necessary so that the first endpoint is not larger than the last. Set \(y_u=1\) for \(u\in V(P)\), \(s_{v_1}=t_{v_k}=1\), and \(x_{uv}=1\) for consecutive pairs on~\(P\). Then \eqref{eq:one_start}--\eqref{eq:combined} and~\eqref{eq:symbreak} hold by construction; \eqref{eq:degree} holds since internal vertices have two selected incident edges and endpoints one; \eqref{eq:induced} holds since any edge with both endpoints selected joins consecutive path vertices; and \eqref{eq:separator} holds since for nonadjacent \(a,b\in Y\) the \(a\)-\(b\) subpath of~\(P\) meets every \(a,b\)-separator.

Combining Claims~(i) and~(ii), formulation~\eqref{eq:formulation} is correct for \LIP{} on every graph with at least one edge.

\end{proof}

\section{\texorpdfstring{Proof of Proposition~\ref{prop:flow_correct} (Flow Formulation Correctness)}{Proof of Proposition 4 (Flow Formulation Correctness)}}\label{app:proof_flow}

We prove Proposition~\ref{prop:flow_correct}.

\begin{proof}
Let $(y,x,e,g,f,f^r)$ be an integer feasible solution of~\eqref{eq:flow}, and let $W=\{v\in V:y_v=1\}$.

Constraints~\eqref{eq:flow:xu}--\eqref{eq:flow:xlb} enforce $x_{uv}=1$ if and only if both endpoints of $\{u,v\}$ are selected, so the activated edges are exactly the edges of~$G[W]$. By~\eqref{eq:flow:deg}--\eqref{eq:flow:epy}, exactly two selected vertices have degree~1 in $G[W]$ and all other selected vertices have degree~2.

It remains to prove connectivity. Suppose $G[W]$ has two components $W_1, W_2$, with the unique flow root~\eqref{eq:flow:oneroot} in $W_1$. Each $w\in W_2$ needs one net unit of inflow by~\eqref{eq:flow:fb}, but every edge leaving $W_2$ has zero flow capacity ($x$-variable zero) and only the root receives super-root flow by~\eqref{eq:flow:frc} and~\eqref{eq:flow:oneroot}; no flow reaches $W_2$, a contradiction. Hence $G[W]$ is connected, and a connected graph with exactly two degree-1 vertices and all others of degree~2 is a path; since the selected edges are exactly those of the induced subgraph, the solution encodes an induced path.

Conversely, any induced path yields a feasible solution by setting $y$ and $x$ according to the selected vertices and edges, setting the two endpoints to one in $e$, choosing one endpoint as the root, and routing one unit of flow to each selected vertex along the directed path.
\end{proof}

\section{\texorpdfstring{Proof of Proposition~\ref{prop:flow_dominates_base} (LP-Projection Dominance)}{Proof of Proposition 5 (LP-Projection Dominance)}}\label{app:proof_dominance}

We prove Proposition~\ref{prop:flow_dominates_base}.

\begin{proof}
Let $(y,x,e,g,f)$ be feasible for the LP relaxation of the flow formulation~\eqref{eq:flow}.  We construct fractional start and terminal variables $(s,t)$ such that $(y,x,s,t)$ is feasible for the LP relaxation of formulation~\eqref{eq:formulation} without the separator inequalities~\eqref{eq:separator}; this proves $P_{\textsc{Flow}}^{y,x} \subseteq P_{\textsc{Sep-Base}}^{y,x}$.

Order the vertices $v_1 < v_2 < \cdots < v_n$ as in constraint~\eqref{eq:symbreak}, let $C_k = \sum_{i \le k} e_{v_i}$ be the cumulative endpoint mass ($C_0 = 0$, $C_n = 2$ by~\eqref{eq:flow:twoep}), and define $s_{v_k} = \min(C_k, 1) - \min(C_{k-1}, 1)$ and $t_{v_k} = e_{v_k} - s_{v_k}$ for $k = 1, \ldots, n$; that is, the first unit of endpoint mass in index order is assigned to the start variables and the second unit to the terminal variables.  We verify each constraint family.  (i)~$\sum_v s_v = \min(C_n,1) = 1$ and $\sum_v t_v = C_n - 1 = 1$, so \eqref{eq:one_start}--\eqref{eq:one_term} hold.  (ii)~$0 \le s_{v_k} \le e_{v_k}$ by construction, hence $t_{v_k} \ge 0$ and $s_{v_k} + t_{v_k} = e_{v_k} \le y_{v_k}$ by~\eqref{eq:flow:epy}, so \eqref{eq:combined} holds, and all variables lie in $[0,1]$.  (iii)~The degree equation~\eqref{eq:degree} reads $x(\delta(v)) = 2y_v - s_v - t_v = 2y_v - e_v$, which is exactly~\eqref{eq:flow:deg}.  (iv)~For the ordering constraints~\eqref{eq:symbreak}, take $u = v_j$ and $v = v_k$ with $j < k$ and suppose $t_{v_j} > 0$.  Then $s_{v_j} < e_{v_j}$, which by the definition of $s$ forces $C_j > 1$; hence $C_{k-1} \ge C_j > 1$ and $s_{v_k} = 1 - 1 = 0$.  Therefore $s_{v_k} + t_{v_j} = t_{v_j} \le e_{v_j} \le 1$; and if $t_{v_j} = 0$ then $s_{v_k} + t_{v_j} = s_{v_k} \le 1$.  (v)~The induced-edge inequality~\eqref{eq:induced} coincides with the McCormick inequality~\eqref{eq:flow:xlb}.  The remaining flow constraints only restrict the flow polytope further, so every projected point of $P_{\textsc{Flow}}^{y,x}$ lies in $P_{\textsc{Sep-Base}}^{y,x}$.
\end{proof}

\section{\texorpdfstring{Proofs of Propositions~\ref{prop:c4}--\ref{prop:bip} (Valid Inequalities)}{Proofs of Propositions 6-8 (Valid Inequalities)}}\label{app:proof_vi}

We prove the valid inequalities for the flow formulation stated in Section~\ref{subsec:validineq}.

\begin{proof}[Proof of Proposition~\ref{prop:c4}]
Suppose all four vertices are selected. Each vertex then has two selected neighbors within the cycle, so the degree equation~\eqref{eq:flow:deg} implies $e_v=0$ for all four vertices. This contradicts~\eqref{eq:flow:twoep}, which requires exactly two endpoints overall. Hence at most three vertices of an induced 4-cycle can be selected.
\end{proof}

\begin{proof}[Proof of Proposition~\ref{prop:cn}]
If $y_u=y_v=1$, the inequality reduces to $\sum_{w\in C}y_w\le 1$. If two common neighbors $w_1,w_2\in C$ were also selected, then either $\{u,w_1,v,w_2\}$ would induce a 4-cycle forbidden by Proposition~\ref{prop:c4}, or the selected subgraph would contain a triangle, which is incompatible with an induced path. Hence at most one common neighbor can be selected. If $y_u+y_v\le 1$, then $(k-1)(y_u+y_v)\le k-1$, so the inequality reduces to $\sum_{w\in C}y_w\le 2k-1-(k-1)(y_u+y_v)\ge k$, which holds since $|C|=k$ and each $y_w\in\{0,1\}$.
\end{proof}

\begin{proof}[Proof of Proposition~\ref{prop:bip}]
Every induced path in a bipartite graph alternates between $L$ and~$R$. If both endpoints lie in $L$, then the path contains one more selected vertex in $L$ than in $R$, so both sides of~\eqref{eq:bip_balance} equal~2. If both endpoints lie in $R$, both sides equal~$-2$. If one endpoint lies in each part, then the selected vertices are balanced and both sides equal~0.
\end{proof}

\section{MIP Sensitivity Analysis}\label{app:mip_sens}

Table~\ref{tab:mip_ablation} reports the optimality gap for each of the eight experimental configurations on all 23 benchmark instances.  A dash~(--) indicates that the solver failed to produce a finite gap (e.g., due to an excessively large root LP relaxation), and an entry marked with~$\dagger$ denotes an out-of-memory failure.

\begin{table}[ht!]
\centering
\footnotesize
\caption{Optimality gap (\%) under each of the eight experimental configurations. ``H'' denotes heuristic warm start, ``V'' denotes valid inequalities, and ``H+V'' denotes both. Bold values mark the best (smallest finite) gap for each instance. A dash indicates no finite gap was obtained; $\dagger$ marks an out-of-memory failure.}
\label{tab:mip_ablation}
\setlength{\tabcolsep}{3.5pt}
\renewcommand{\arraystretch}{1.05}
\begin{tabular}{ll rrrr rrrr}
\toprule
& & \multicolumn{4}{c}{Separator-based (CUT)} & \multicolumn{4}{c}{Flow-based (FLOW)} \\
\cmidrule(lr){3-6} \cmidrule(lr){7-10}
Class & Instance & Base & +H & +V & +H+V & Base & +H & +V & +H+V \\
\midrule
\multirow{3}{*}{Hypercube}
& \texttt{7-cube}   & 24.2 & 23.9 & 22.7 & 22.7 & 13.6 & \textbf{12.1} & 15.0 & 15.0 \\
& \texttt{8-cube}   & 33.8 & 31.9 & 34.1 & 31.9 & 31.3 & \textbf{27.1} & 28.9 & 30.3 \\
& \texttt{9-cube}   & 53.8 & 40.0 & 41.5 & 39.8 & 38.7 & 38.4 & 41.0 & \textbf{36.0} \\
\midrule
\multirow{6}{*}{Random}
& \texttt{Rand\_200\_796}   & 12.4 & 12.4 & \textbf{9.4} & 13.4 & 12.4 & 11.3 & 11.3 & 12.4 \\
& \texttt{Rand\_200\_3184}  & \textbf{33.9} & 35.7 & 48.5 & 46.3 & 35.7 & \textbf{33.9} & 45.5 & 42.4 \\
& \texttt{Rand\_200\_12139} & 83.6 & 82.1 & 90.0 & 88.0 & \textbf{80.3} & 81.5 & 96.0 & 88.0 \\
& \texttt{Rand\_300\_1644}  & \textbf{29.1} & 30.4 & 29.3 & 30.7 & 34.0 & 29.5 & 31.5 & 30.9 \\
& \texttt{Rand\_300\_7026}  & 67.3 & 59.6 & 68.6 & 60.0 & 61.2 & \textbf{58.4} & 65.7 & 60.0 \\
& \texttt{Rand\_300\_27209} & 91.1 & 90.2 & --   & $\dagger$ & 89.5 & \textbf{88.9} & 98.7 & $\dagger$ \\
\midrule
\multirow{3}{*}{Toroidal}
& \texttt{Toro\_10\_10}  & \textbf{0.0} & 3.3 & \textbf{0.0} & \textbf{0.0} & \textbf{0.0} & \textbf{0.0} & \textbf{0.0} & \textbf{0.0} \\
& \texttt{Toro\_20\_20}  & 0.8 & 0.4 & \textbf{0.0} & \textbf{0.0} & \textbf{0.0} & \textbf{0.0} & \textbf{0.0} & \textbf{0.0} \\
& \texttt{Toro\_23\_23}  & 1.1 & 0.9 & 0.9 & 0.9 & \textbf{0.0} & \textbf{0.0} & \textbf{0.0} & \textbf{0.0} \\
\midrule
\multirow{5}{*}{BA ($d\!=\!10$)}
& \texttt{ba.1000.10.0} & 43.5 & 40.2 & 41.2 & 41.4 & \textbf{38.2} & 41.0 & 42.2 & 43.2 \\
& \texttt{ba.1000.10.1} & 40.8 & 41.0 & 49.8 & 43.9 & 41.6 & \textbf{39.7} & 44.3 & 43.4 \\
& \texttt{ba.1000.10.2} & \textbf{39.6} & 41.2 & 47.0 & 43.0 & 40.5 & 42.8 & 46.7 & 43.1 \\
& \texttt{ba.1000.10.3} & 40.3 & 41.5 & 45.1 & 41.9 & 39.9 & \textbf{39.5} & 41.2 & 41.1 \\
& \texttt{ba.1000.10.4} & \textbf{41.6} & 43.3 & 49.0 & 43.3 & 44.6 & 43.7 & 42.3 & 42.8 \\
\midrule
\multirow{5}{*}{BA ($d\!=\!3$)}
& \texttt{ba.1000.3.0} & 67.6 & 53.8 & --  & -- & 62.0 & 54.1 & 57.7 & \textbf{53.1} \\
& \texttt{ba.1000.3.1} & 58.4 & 52.2 & --  & -- & 56.9 & \textbf{51.8} & 56.8 & 52.9 \\
& \texttt{ba.1000.3.2} & 61.2 & \textbf{52.2} & --  & -- & 57.6 & \textbf{52.2} & 55.9 & 52.5 \\
& \texttt{ba.1000.3.3} & 57.7 & 53.4 & --  & -- & 56.3 & 53.2 & 56.7 & \textbf{52.4} \\
& \texttt{ba.1000.3.4} & 55.3 & \textbf{52.3} & --  & -- & 58.3 & 53.2 & 58.0 & 52.5 \\
\midrule
\multirow{1}{*}{Yeast}
& \texttt{yeast} & -- & -- & -- & -- & 35.0 & \textbf{34.5} & 35.2 & 34.7 \\
\bottomrule
\end{tabular}
\end{table}

Three patterns emerge.  First, the \emph{heuristic warm start consistently improves primal performance}, most dramatically on BA~($d=3$) instances (average CUT gap 60.0\% to 52.8\%); on yeast no CUT configuration produces a finite gap, while FLOW with heuristic achieves 34.5\%.  Second, the \emph{valid inequalities have a mixed effect}: helpful on sparse instances (toroidal grids, \texttt{Rand\_200\_796}) but counterproductive on dense ones, where combinatorially many 4-cycle constraints overwhelm the LP solver; on \texttt{Rand\_300\_27209} the FLOW model with valid inequalities exceeds 20 million constraints and runs out of memory, and on all five BA~($d=3$) instances CUT with valid inequalities fails entirely.  Third, \emph{FLOW produces tighter upper bounds} (closing all toroidal instances and giving the only finite bound on yeast), while CUT sometimes finds competitive incumbents via lazy separator cuts; this complementarity motivates reporting the best results across both formulations.

\section{\texorpdfstring{Proof of Theorem~\ref{thm:heuristic_complexity} (Time Complexity)}{Proof of Theorem 3 (Time Complexity)}}\label{app:proof_complexity}

We prove Theorem~\ref{thm:heuristic_complexity}.

\begin{proof}
We decompose the running time into preprocessing and the three search phases used for each start vertex and scoring function.

\medskip
\noindent\emph{Preprocessing.}
Computing all eccentricities requires one BFS from each vertex; each BFS costs \(O(n+m)\) (the \(n\) term covers initializing distance labels, so the bound also holds for disconnected graphs), for a total of \(O(n(n+m))\).  Precomputing adjacency sets and sorting by eccentricity are dominated by this term.

\medskip
\noindent\emph{Cost of one extension step.}
By Lemma~\ref{lem:eligible_complexity}, the eligible set \(\mathcal E(P)\) can be computed in \(O(\Delta^2)\) time. The algorithm maintains a reference-count array \(\mathrm{cnt}[z]\), the number of path-interior vertices adjacent to~\(z\).  A vertex is blocked if and only if \(\mathrm{cnt}[z]>0\), which is an \(O(1)\) query.  When the path extends by one vertex, the array is updated in \(O(\Delta)\) time; backtracking pops reverse the update in \(O(\Delta)\) time.

Given this array, each scoring function can be evaluated over all \(|\mathcal E(P)|\le \Delta\) candidates in \(O(\Delta^2)\) total: eccentricity scoring is \(O(\Delta)\); look-ahead scoring checks \(O(\deg(w))\) neighbors per candidate via the count array; min-block scoring is symmetric.  Therefore, one extension step costs \(O(\Delta^2)\).

\medskip
\noindent\emph{Phase costs.}
Greedy extension performs at most \(n\) steps: \(O(n\Delta^2)\).
Backtracking performs at most \(n+B\) steps: \(O((n+B)\Delta^2)\).
Deep restart performs \(R\) rounds of at most \(n+B'\) steps each: \(O(R(n+B')\Delta^2)\).

\medskip
\noindent\emph{Total.}
Summing over all \(n\) start vertices and \(S=3\) scoring functions and adding preprocessing:
\[
O\!\left(n(n+m) \;+\; n \cdot S \cdot \bigl(n+B+R(n+B')\bigr)\cdot \Delta^2\right).
\]
\end{proof}

\section{\texorpdfstring{Proof of Theorem~\ref{thm:heur_exact} (Exactness on Structured Classes)}{Proof of Theorem 4 (Exactness on Structured Classes)}}\label{app:proof_exact}

We prove Theorem~\ref{thm:heur_exact}.  Since Algorithm~\ref{alg:heuristic} retains the longest path found over all start vertices and scoring functions, it suffices to exhibit one start vertex for which \textsc{GreedyExtend} is already optimal; throughout, ineligibility follows from condition~(ii) of Definition~\ref{def:eligible} (adjacency to an interior vertex).

\begin{proof}
\emph{Paths.}  Let $G$ be a path on $n$ vertices.  Its endpoints attain the maximum eccentricity $n-1$ and are processed first.  Starting from an endpoint, the current path always has exactly one unvisited neighbor at its active end, and that vertex has no other neighbor on the path, so every eligible set is a singleton and greedy extension traverses all $n$ vertices.  As no induced path exceeds $n$ vertices, $\mathrm{OPT}=n$.

\emph{Cycles.}  Let $G$ be a cycle $v_1v_2\cdots v_nv_1$, $n\ge3$, and suppose greedy starts at $v_1$ and selects $v_2$.  Vertices are appended consecutively, each adjacent only to its predecessor among the selected vertices.  At order $n-1$, the remaining vertex $v_n$ is adjacent to the endpoint $v_{n-1}$ but also to the interior vertex $v_1$, hence ineligible.  Selecting all $n$ vertices induces a cycle, so $\mathrm{OPT}=n-1$.

\emph{Complete graphs.}  Let $G=K_n$ with $n\ge2$.  After one extension the path is $(v_1,v_2)$, and every remaining vertex is adjacent to the interior vertex $v_1$, so greedy stops at order~2.  Any three vertices of $K_n$ induce a triangle, so $\mathrm{OPT}=2$.

\emph{Complete bipartite graphs.}  Let $G=K_{a,b}$.  If $a=b=1$, then $G$ is a single edge, and greedy extension from either vertex attains $\mathrm{OPT}=2$.  Otherwise some part, say~$X$, contains at least two vertices; since Algorithm~\ref{alg:heuristic} tries every start vertex, consider a start $v_1\in X$.  Greedy selects some $v_2$ in the other part~$Y$ and then some $v_3\in X\setminus\{v_1\}$, which is eligible because it is adjacent to $v_2$ but not to $v_1$.  Any fourth vertex either lies in~$X$ and is adjacent to the interior vertex $v_2$, or lies in~$Y$ and is adjacent to the interior vertex $v_1$; in both cases it is ineligible, so greedy stops at order~3.  Conversely, consider any four vertices of $K_{a,b}$: if all lie in one part they induce no edges; if the split is $3{+}1$ they induce the star $K_{1,3}$; and if it is $2{+}2$ they induce $K_{2,2}=C_4$.  None is a path, so $\mathrm{OPT}=3$.  This covers stars $K_{1,b}$, $b\ge2$: take $X$ to be the leaf side; a pass started at the center stops at order~2, but Algorithm~\ref{alg:heuristic} also starts from the leaves.

\end{proof}

\end{document}